\documentclass[preprint]{imsart}

\RequirePackage{amsthm,amsmath,amsfonts,amssymb}
\RequirePackage[numbers,sort&compress]{natbib}
\RequirePackage[colorlinks,citecolor=blue,urlcolor=blue]{hyperref}
\RequirePackage{graphicx}

\RequirePackage[scr]{rsfso}
\RequirePackage[mathcal]{euscript}
\RequirePackage{dsfont,fullpage}
\RequirePackage{tikz}

\startlocaldefs
\numberwithin{equation}{section}
\theoremstyle{plain}

\newtheorem{theorem}{Theorem}[section]
\newtheorem{lemma}[theorem]{Lemma}

\newtheorem{prop}[theorem]{Proposition}
\theoremstyle{remark}

\newtheorem*{example}{Example}

\newtheorem{remark}[theorem]{Remark}

\newcommand{\suml}{\sum\limits}

\newcommand{\intl}{\int\limits}
\newcommand{\liml}{\lim\limits}

\newcommand{\im}{\mathop{\mathrm{Im}}}

\newcommand{\df}{\overset{\mathrm{def}}{=}}

\newcommand{\prob}[2][]{\mathcal{P}_{#1}\! \ifstrempty{#2}{}{\left\{#2\right\}}}
\newcommand{\mexp}[2][]{\mathbb E_{#1}\! \left[#2\right]\!}
\newcommand{\conf}[1]{\mathrm{Conf}\!\left(#1\right)}

\newcommand{\var}[1]{\mathrm{Var}\!\left(#1\right)}
\newcommand{\Law}{\mathrm{Law}}

\renewcommand{\phi}{\varphi}
\renewcommand{\epsilon}{\varepsilon}
\renewcommand{\kappa}{\varkappa}
\renewcommand{\tilde}{\widetilde}
\renewcommand{\hat}{\widehat}

\newcommand{\myexp}[1]{\exp\! \left(#1\right)}
\newcommand{\GammaF}[1]{\Gamma\! \left(#1\right)}
\newcommand{\GammaFPrime}[1]{\Gamma'\! \left(#1\right)}

\newcommand{\R}{\mathbb{R}}
\newcommand{\C}{\mathbb{C}}
\newcommand{\N}{\mathbb{N}}
\newcommand{\Z}{\mathbb{Z}}

\newcommand{\crit}{\mathcal{C}}
\newcommand{\critb}{\mathcal{C}_{\mathrm{bulk}}}

\usetikzlibrary{decorations.pathreplacing}
\usetikzlibrary{arrows,decorations.markings,intersections}
\usetikzlibrary{shapes.misc}
\usetikzlibrary{patterns}
\tikzset{cross/.style={cross out, draw=black, minimum size=2*(#1-\pgflinewidth), inner sep=0pt, outer sep=0pt}, cross/.default={2pt}}
\endlocaldefs

\begin{document}

\begin{frontmatter}
	\title{Critical process: rigidity and variance saturation}
	\runtitle{Critical process: rigidity and variance saturation}

	\begin{aug}
		\author{\fnms{Sergey}~\snm{Berezin}\ead[label=e1]{sberezin@kth.se} \orcid{0000-0003-4885-7794}}

		\address{Department of Mathematics, KTH Royal Institute of Technology}
	\end{aug}

	\begin{abstract}
		The \textit{critical determinantal point process} arises as the universal soft-edge scaling limit for products of random matrices in the critical regime, where the matrix dimensions and the number of factors grow simultaneously, with their ratio converging to a positive constant. We investigate several structural and probabilistic properties of this process, relying on a detailed asymptotic analysis of its correlation kernel. We show that this process is \textit{intrinsically} non-Hermitian, that is, no Hermitian kernel can generate the same determinantal law. We further prove that the process almost surely has infinitely many particles and establish its number rigidity. A central part of our analysis concerns the asymptotic behavior of the variance of interval counting statistics. This analysis reveals a phenomenon known as \textit{variance saturation} and identifies the underlying mechanism as \textit{oscillatory cancellation} due to the vanishing of the zero mode. Analogous results are established for the critical bulk case.
	\end{abstract}



\end{frontmatter}

\section{Introduction and main results}
\subsection{Critical determinantal point process}
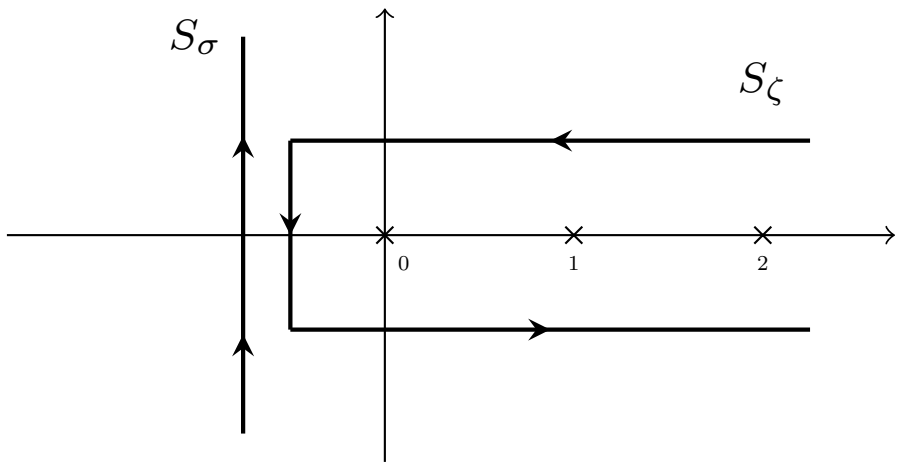
\begin{figure}[ht!]
	\centering
	\begin{tikzpicture}[scale=2.5]
		\begin{scope}[compass style/.style={color=black}, color=black, decoration={markings,mark= at position 0.5 with {\arrow{stealth}}}]
			\draw[->] (-1.,0) -- (1.35,0);
			\draw[->] (0,-0.6) -- (0,0.6);

			\draw[thick, postaction=decorate] (-0.25,-0.25) -- (1.125,-0.25);
			\draw[thick, postaction=decorate] (1.125,0.25) -- (-0.25,0.25);
			\draw[thick, postaction=decorate] (-0.25,0.25) -- (-0.25,-0.25);

			\node at (1,+0.4) {${S}_{\zeta}$};

			\draw (0,0) node [cross] {};
			\draw (0.5,0) node [cross] {};
			\draw (1,0) node [cross] {};

			\node at (1.0,-0.075) {\scalebox{0.5}{$2$}};			
			\node at (0.5,-0.075) {\scalebox{0.5}{$1$}};
			\node at (0.05,-0.075) {\scalebox{0.5}{$0$}};

			\draw[thick, postaction=decorate] (-0.375,-0.525) -- (-0.375,0);
			\draw[thick, postaction=decorate] (-0.375,0) -- (-0.375,0.525);

			\node at (-0.5,0.525) {$S_{\sigma}$};
		\end{scope}
	\end{tikzpicture}
	\caption{The integration contours~${S}_\sigma$ and~${S}_{\zeta}$}
	\label{contour1}
\end{figure}

Fix a probability space~$(\Omega,\mathcal{F},\mathcal{P})$, and consider the unique (in law) determinantal point process~$\crit$ on the configuration space~$\conf{\R}$, governed by the kernel
\begin{equation}
	\label{eq:lim_kern}
	\begin{aligned}
		K(x, y) = \intl_{{S}_{\sigma}}\frac{d\sigma}{2\pi i} \intl_{{S}_{\zeta}} \frac{d\zeta}{2 \pi i} \  \frac{e^{\frac{t\sigma^2}{2}}\GammaF{-\zeta}}{e^{\frac{t \zeta^2}{2}}\GammaF{-\sigma}} \frac{e^{-x\zeta+y\sigma}}{\sigma-\zeta}, \quad x,y \in \R,
	\end{aligned}
\end{equation}
where the contours of integration~$S_\sigma$ and~$S_\zeta$ are as in Fig.~\ref{contour1}. 

The process~$\crit$ is known as the \textit{soft-edge critical determinantal point process}, or simply as the \textit{critical process}. It first appeared as the soft-edge scaling limit for the singular-value spectrum of a product of Ginibre random matrices in the \textit{critical regime}. In this regime, the sizes of matrices and the number of factors in the product grow to infinity at proportional rates. The study of this regime was initiated by G.~Akemann, Z.~Burda, and M.~Kieburg~\cite{AkemannBurdaKieburg1,AkemannBurdaKieburg2}, who also found an expression for the governing kernel. An alternative, double contour integral representation~\eqref{eq:lim_kern} was discovered by D.-Z.~Liu, D.~Wang, and Y.~Wang~\cite{LiuWangWang}.

The integrand in~\eqref{eq:lim_kern} is a meromorphic function in~$\zeta$, with simple poles at non-negative integers and at~$\zeta=\sigma$. Calculating the residues yields
\begin{equation}
	\label{eq:kern_via_sum}
	K(x, y) = \suml_{k=0}^\infty  \Phi_k(x) \Psi_k(y),
\end{equation}
where
\begin{equation}
	\label{eq:psi_phi}
	\Phi_k(x) =  \frac{1}{k!} e^{-\frac{t k^2}{2} - x k}, \quad \Psi_k(y) = (-1)^k \intl_{{S}_{\sigma}}  \frac{e^{\frac{t\sigma^2}{2}+y \sigma}}{\GammaF{-\sigma}} \frac{1}{k-\sigma}\, \frac{d\sigma}{2 \pi i}.
\end{equation}

The critical process~$\crit$ is a relatively new object, and is considerably less well understood than the classical sine, Airy, and Bessel processes. At the same time, it is universal and appears in several natural random matrix models (e.g., see A.~Ahn~\cite{Ahn}, S.~Berezin and E.~Strahov~\cite{BerezinStrahov2}, and D.~Wang and T.~Wolfs~\cite{WangWolfs}). From the perspective of determinantal point processes, $\crit$ is of particular interest because of its structural properties: generated by a non-orthogonal projector kernel, it is an example of a process that exhibits \textit{intrinsic non-Hermiticity}, meaning that no Hermitian kernel, with respect to any reference measure, can generate the same determinantal law on the space of configurations. This is an inherent property of the determinantal measure itself, rather than merely the non-Hermiticity of a particular kernel representation. Indeed, there are determinantal processes that admit both Hermitian and non-Hermitian kernels, and the two kernels need not be gauge equivalent. Consequently, the intrinsic non-Hermiticity of~$\crit$ is not immediately apparent; we establish it through a detailed analysis of the left-tail behavior of the process, using the asymptotics of the kernel~\eqref{eq:lim_kern}. The right-tail behavior, by contrast, is better understood, thanks to a result of S.~Berezin and E.~Strahov~\cite{BerezinStrahov}, who obtained an expression for the gap probability analogous to the celebrated Tracy--Widom formula for the Airy process. The reproducing (or projector) property of the kernel is not immediate either: first, we establish bounds that provide global control of the kernel, and then apply a particular regularization procedure to justify interchanging the integrals and sums.

Our analysis reveals another unexpected feature of the critical process: the variance of the number of particles in a right half-line remains bounded as its left endpoint tends to negative infinity, even though the expected number of particles becomes infinitely large. Additionally, the variance displays a non-trivial oscillatory behavior. This contrasts with many classical determinantal point processes, for which the variance has logarithmic growth. The underlying mechanism behind variance saturation is \textit{oscillatory cancellation} in the integral that determines the variance. Such boundedness of the variance, despite the divergence of the expected number of particles, is known as \textit{variance saturation}. K.~Johansson~\cite{Johansson} identified this behavior in his study of processes arising from non-intersecting Brownian motions started from equidistant points. A similar phenomenon was subsequently observed for processes related to non-intersecting Brownian motions with drifts by L.~Jones and N.~O'Connell~\cite{JonesOConnell}, and for non-intersecting random walks by J.~Breuer and M.~Duits~\cite{BreuerDuits}. A simple example of a Hermitian determinantal point process with variance saturation was given by A.~Soshnikov~\cite[Section~4, Remark~13]{Soshnikov}. 

We believe that our results are related to those in~\cite{Johansson, JonesOConnell, BreuerDuits}. The connection can be understood heuristically as follows. The critical process~$\crit$ can be realized as a scaling limit for the non-intersecting Brownian motions with equidistant drifts, as shown by A.~Ahn~\cite{Ahn}. By a result of L.~Jones and N.~O'Connell~\cite{JonesOConnell}, at time one the drifts and the starting position of particles can be interchanged without changing the law (see also M.~Katori~\cite{Katori} for a development of this result). Then, we arrive at a situation similar to that in~\cite{Johansson}, for which the variance saturation is already known. Since this is a purely heuristic argument, it is of interest to derive our result directly from stochastic differential equations describing non-intersecting Brownian motions.

The structural features of the critical process have important consequences for our analysis. Its non-Hermiticity prevents us from directly using certain standard results for determinantal point processes. In particular, the celebrated Shirai--Takahashi--Macchi--Soshnikov theorem, which provides conditions for the existence and uniqueness of a determinantal point process, is not applicable. Instead, for the critical process~$\crit$, existence and uniqueness follow directly from its definition as a scaling limit of finite-size processes. Indeed, D.-Z.~Liu, D.~Wang, and Y.~Wang~\cite{LiuWangWang} established locally uniform convergence of the corresponding kernels, which implies convergence of Fredholm determinants that define the processes. Similarly, a simple criterion due to A.~Soshnikov~\cite[Theorem~4]{Soshnikov}, which gives a necessary and sufficient condition in terms of the first moment for a process to have infinitely many particles almost surely, does not hold for intrinsically non-Hermitian processes. We therefore rely on second-moment estimates, making the  asymptotic behavior of the variance central to our analysis.

We also establish another important probabilistic property of the critical process: its number rigidity in the sense of S.~Ghosh and Y.~Peres~\cite{Ghosh, GhoshPeres}. This means that the number of particles inside a given bounded Borel set is determined by the restriction of the configuration to the complement of this set, with probability one. Since the process is intrinsically non-Hermitian, the criteria developed by A.~I.~Bufetov~\cite{Bufetov} for Hermitian kernels cannot be applied directly. We adapt the corresponding argument, using the same test functions, and establish global bounds on the kernel to prove rigidity.

The critical process~$\crit$ has appeared as the \textit{soft-edge} scaling limit for products of random matrices in the critical regime. The corresponding bulk analog is the \textit{critical bulk determinantal process}~$\critb$, or simply the \textit{critical bulk process}, which is governed by the kernel
\begin{equation}
	\label{eq:kern_bulk}
	\hat{K}(x,y) =\frac{1}{t} \suml_{\lambda \in \Lambda_t} e^{-\frac{t \lambda^2}{2} + i \lambda x} \frac{\sin{\left(\frac{\pi}{t} (x - y) + i \pi \lambda\right)}}{\frac{\pi}{t} (x - y) + i \pi \lambda},\quad x,y \in \R, 
\end{equation}
where the summation is over the lattice~$\Lambda_t=\frac{2 \pi}{t} \Z$. Note that 
\begin{equation}
	\hat{K}(-x,-y)=\hat{K}(x,y),\quad \hat{K}(x + t n,y + t n) = \hat{K}(x,y), \quad n \in \Z,
\end{equation}
and thus the critical bulk process is symmetric about zero and invariant under translations by integer multiples of~$t$,
\begin{equation}
	\label{eq:bulk_symm}
	\Law{(-\critb)} = \Law{(\critb)},\quad \Law{(\critb+n t)} = \Law{(\critb)}, \quad n \in \Z.
\end{equation}
The critical bulk process~$\critb$ can be viewed as a periodic analogue of the classical sine process. While it is determinantal, it is no longer translation invariant and, as we shall see, exhibits genuinely new structural features associated with the critical regime. 

By Theorem~3.3 of D.-Z.~Liu, D.~Wang, and Y.~Wang~\cite{LiuWangWang}, the process~$\critb$ is the left-tail scaling limit of~$\crit$, which also follows from our asymptotic analysis. We show that all the results stated above for the critical process carry over to the critical bulk process. The corresponding proofs are, in fact, more direct.

The key ingredient that makes our further analysis of the critical process~$\crit$ possible is the following representation for~\eqref{eq:lim_kern}. Use the reflection formula for~$\GammaF{-\sigma}$ to rewrite~$\Psi_k(y)$ in~\eqref{eq:psi_phi} as 
\begin{equation}
	\label{eq1.4}
	\Psi_k(y)= \intl_{{S}_{\sigma}}  \ \GammaF{\sigma + 1} e^{\frac{t\sigma^2}{2}+y \sigma} \frac{\sin{\pi(k-\sigma)}}{\pi(k-\sigma)} \frac{d\sigma}{2 \pi i},
\end{equation}
and recall that
\begin{equation}
	\label{eq:sin_kern_int}
	\frac{\sin{\pi a}}{\pi a} = \frac{1}{2\pi} \intl_{-\pi}^{\pi} e^{-i \theta a}\, d\theta.
\end{equation}
Note that the sign~$(-1)^k$ is conveniently absorbed into the sine in~\eqref{eq1.4}. Plugging in~\eqref{eq:sin_kern_int} into~\eqref{eq1.4} and pulling the $\theta$-integral all the way out in~\eqref{eq:kern_via_sum} yields
\begin{equation}
	\label{eq:KviaAB}
	K(x, y) = \frac{1}{2\pi} \intl_{-\pi}^{\pi} A(x; \theta) B(y; \theta)\, d\theta, 
\end{equation}
where
\begin{equation}
	\label{eq:A_and_B}
	A(x; \theta) = \suml_{k=0}^\infty \frac{e^{-\frac{t k^2}{2}- k(x+i \theta)}}{k!}, \quad B(y; \theta) = \intl_{S_{\sigma}} \GammaF{\sigma + 1} e^{\frac{t \sigma^2}{2}+\sigma(y + i \theta)}\ \frac{d \sigma}{2 \pi i}.
\end{equation}
We note that there are several expressions of a similar nature for~$K(x,y)$; however, this one is particularly useful since the $\theta$-integral is over a \textit{finite} interval.

\subsection{Variance of counting statistics}
Let~$f: \R \to \R$ be a bounded Borel function. We will be interested in additive statistics,
\begin{equation}
	\suml_{x \in \crit} f(x),
\end{equation}
assuming the expression is well-defined almost surely. The following proposition establishes a convenient formula for the variance of linear statistics of the critical kernel.
\begin{prop}
	\label{prop1.1}
	The kernel~$K(x,y)$ given by~\eqref{eq:lim_kern} is reproducing,
	\begin{equation}
		\label{prop1.1:repr_prop}
		\intl_{-\infty}^{+\infty} K(x,u) K(u,y) \, du = K(x,y).
	\end{equation}
	Let~$f:\R \to \R$ be a bounded Borel function such that
	\begin{equation}
		\label{prop1.1:cond}
		\intl_{-\infty}^{+\infty} |f(x)| K(x,x)\, dx < \infty,\quad \intl_{-\infty}^{+\infty}\intl_{-\infty}^{+\infty} (f^2(x) + f^2(y)) |K(x,y)K(y,x)| \, dx dy < \infty.
	\end{equation}
	Then,
	\begin{equation}
		\label{eq:prop11_conv}
		\suml_{x \in \crit} |f(x)| < \infty \mbox{ almost surely}, \quad \mexp{\left(\suml_{x \in \crit} f(x)\right)^2} < \infty,
	\end{equation}
	and the following identity holds
	\begin{equation}
		\label{eq:prop11_var}
		\var{\suml_{x \in \crit} f(x)} = \frac{1}{2} \intl_{-\infty}^{+\infty} \intl_{-\infty}^{+\infty} (f(x) - f(y))^2 K(x,y)K(y,x)\, dx dy. 
	\end{equation}
\end{prop}
\begin{remark}
	For orthogonal projector kernels, the representation~\eqref{eq:prop11_var} for the variance is well-known.
\end{remark}
\begin{remark}
	It follows from Lemma~\ref{lemma2} that the conditions of this proposition are satisfied for the indicator~$f(x)=\mathds{1}_{[a,+\infty)}(x)$, $a \in \R$. In particular,
	\begin{equation}
		\mexp{(\#_{[a,+\infty)}(\crit))^2} < \infty,
	\end{equation}
	and the formula for the variance~\eqref{eq:prop11_var} becomes
	\begin{equation}
		\var{\#_{[a,+\infty)}(\crit)} = \intl_{a}^{+\infty} \intl_{-\infty}^a K(x,y) K(y,x)\, dx dy.
	\end{equation}
\end{remark}
The proof of this proposition relies on Lemma~\ref{lemma2} from Section~\ref{sec:aux}. 
\begin{proof}
	Let us first assume that the reproducing property~\eqref{prop1.1:repr_prop} holds. Recall that the first and the second correlation functions are given by $\varrho_1(x) = {K}(x,x)$ and~$\varrho_2(x,y) = {K}(x,x){K}(y,y)-{K}(x,y){K}(y,x)$. The first condition in~\eqref{prop1.1:cond} ensures that
	\begin{equation}
		\mexp{\suml_{x \in \crit} |f(x)|} =\intl_{-\infty}^{+\infty} |f(x)| \varrho_1(x)\, dx < \infty,
	\end{equation}
	and thus~$\suml_{x \in \crit} |f(x)| < \infty$ almost surely, due to Markov's inequality. Write
	\begin{equation}
		\label{eq:prop1.1_proof_2.31}
		\left(\suml_{x \in \crit} f(x)\right)^2 = \suml_{\substack{x,y \in \crit\\x \ne y}} f(x) f(y) + \suml_{x \in \crit} f^2(x).
	\end{equation}
	The second condition in~\eqref{prop1.1:cond} implies
	\begin{equation}
		\intl_{-\infty}^{+\infty}\intl_{-\infty}^{+\infty} |f(x)f(y)\, {K}(x,y){K}(y,x)| \, dx dy \le \frac{1}{2} \intl_{-\infty}^{+\infty}\intl_{-\infty}^{+\infty} (f^2(x) + f^2(y)) |{K}(x,y){K}(y,x)| \, dx dy < \infty,
	\end{equation}
	and thus
	\begin{equation}
		\mexp{\suml_{\substack{x,y \in \crit\\x \ne y}} |f(x) f(y)|} = \intl_{-\infty}^{+\infty}\intl_{-\infty}^{+\infty} |f(x)f(y)| \varrho_2(x,y)\, dx dy < \infty.
	\end{equation}
	The reproducing property together with the second condition in~\eqref{prop1.1:cond} shows that
	\begin{equation}
		\mexp{\suml_{x \in \crit} f^2(x)} = \intl_{-\infty}^{+\infty} f^2(x) {K}(x,x)\, dx = \intl_{-\infty}^{+\infty} \intl_{-\infty}^{+\infty} f^2(x) {K}(x,y){K}(y,x)\, dx dy <
		\infty.
	\end{equation}
	Therefore, it follows from~\eqref{eq:prop1.1_proof_2.31} that
	\begin{equation}
		\mexp{\left(\suml_{x \in \crit} f(x)\right)^2} < \infty.
	\end{equation}
	In particular, the variance~$\var{\suml_{x \in \crit} f(x)}$ exists, and we can write
	\begin{equation}
		\begin{aligned}
			\var{\suml_{x \in \crit} f(x)} = &\mexp{\left(\suml_{x \in \crit} f(x)\right)^2} - \left(\mexp{\suml_{x \in \crit} f(x)}\right)^2 \\
			&=\intl_{-\infty}^{+\infty}\intl_{-\infty}^{+\infty} f(x) f(y) \varrho_2(x,y) \, dx dy + \intl_{-\infty}^{+\infty} f^2(x) \varrho_1(x)\, dx - \left(\intl_{-\infty}^{+\infty} f(x) \varrho_1(x)\, dx\right)^2.
		\end{aligned}
	\end{equation}
	Simplifying the latter expression, we obtain
	\begin{equation}
		\label{eq2.45}
		\var{\suml_{x \in \crit} f(x)} = \intl_{-\infty}^{+\infty} f^2(x) {K}(x,x)\, dx - \intl_{-\infty}^{+\infty}\intl_{-\infty}^{+\infty} f(x) f(y) {K}(x,y) {K}(y,x) \, dx dy,
	\end{equation}
	and representing~${K}(x,x)$ via the reproducing property leads to~\eqref{eq:prop11_var}.

	It only remains to prove the reproducing property~\eqref{prop1.1:repr_prop}. Set
	\begin{equation}
		\label{eq:repr_int}
		I(x,y) \df \intl_{-\infty}^{+\infty} K(x,u) K(u,y) \, du.
	\end{equation}
	Let us regularize the kernel and the integral in~\eqref{eq:repr_int},
	\begin{equation}
		\label{eq:repr_reg}
		I_{\delta,\epsilon}(x,y) \df \intl_{-\infty}^{+\infty} K(x,u) K_\delta(u,y) e^{-\frac{\epsilon u^2}{2}}\, du,
	\end{equation}
	where~$K_\delta(x,y)$ is obtained from~$K(x,y)$ by shifting~$t \mapsto t+ \delta$, for some small~$\delta > 0$. Lemma~\ref{lemma2} supplies
	\begin{equation}
		|K(x,u) K_\delta(u,y)| \le C \frac{M(x) N_\delta(y) M_\delta(u) N(u)}{(1+|x-u|)(1 + |u-y|)},
	\end{equation}
	where~$N_\delta(y)$ and~$M_\delta(u)$ are obtained from~$N(y)$ and~$M(u)$, respectively, by the same shift~$t \mapsto t+\delta$. The asymptotics~\eqref{eq:prop1_asympt}, together with a simple observation
	\begin{equation}
		M_\delta(u) N(u) =O\left(e^{-\frac{\delta}{2t(t+\delta)} \phi^2(u)}\right) = O(1), \quad u \to -\infty,
	\end{equation}
	uniformly for small~$\delta > 0$, show that
	\begin{equation}
		K(x,u)K_\delta(u, y) \underset{u \to +\infty}{=} O\left(e^{-u}\right), \quad K(x,u)K_\delta(u, y) \underset{u \to -\infty}{=} O\left(\frac{1}{u^2}\right),
	\end{equation}
	also uniformly for small~$\delta > 0$. Consequently, the integrals in both~\eqref{eq:repr_int} and~\eqref{eq:repr_reg} are absolutely convergent, and one has
	\begin{equation}
		\label{eq2.38}
		\liml_{\delta \to +0} \liml_{\epsilon \to +0} I_{\delta, \epsilon}(x,y)= I(x,y).
	\end{equation}

	Substituting the series representation~\eqref{eq:kern_via_sum} for the kernel into~\eqref{eq:repr_reg}, we get
	\begin{equation}
		\label{eq2.39}
		I_{\delta, \epsilon}(x,y) = \intl_{-\infty}^{+\infty} \suml_{k,\ell=0}^\infty \Phi_k(x) \Psi_k(u) \Phi_{\ell}^{(\delta)}(u) \Psi_\ell^{(\delta)}(y) e^{-\frac{\epsilon u^2}{2}} \, du,
	\end{equation}
	where~$\Phi_{\ell}^{(\delta)}(u)$ and~$\Psi_\ell^{(\delta)}(y)$ are obtained from~$\Phi_{\ell}(u)$ and~$\Psi_\ell(y)$, respectively, by making the shift~$t \mapsto t + \delta$. Using the expressions from~\eqref{eq:psi_phi}, we find that
	\begin{equation}
		\Phi_\ell^{(\delta)}(u) \Psi_k(u) = \frac{(-1)^{k}}{\ell!} e^{-\frac{(t+\delta) \ell^2}{2}-u \ell} \intl_{{S}_{\sigma}}  \frac{e^{\frac{t\sigma^2}{2}+u \sigma}}{\GammaF{-\sigma}} \frac{1}{k-\sigma}\, \frac{d\sigma}{2 \pi i}.
	\end{equation}
	Note that in the latter integral, the contour~$S_\sigma$ can be shifted arbitrarily in either direction since the integrand is entire and has the necessary decay at infinity. We change variables~$\sigma \mapsto \ell - \sigma$ and shift the contour to~$i \R$, 
	\begin{equation}
		\label{eq:psi_bound_eq1}
		\Phi_\ell^{(\delta)}(u) \Psi_k(u) = \frac{(-1)^{k}}{\ell!} e^{-\frac{\delta \ell^2}{2}} \intl_{-\infty}^{+\infty} \frac{e^{-\frac{t}{2}(s^2+ 2 i s \ell) - i u s}}{\GammaF{is - \ell} (k - \ell + i s)}\, \frac{ds}{2\pi}.
	\end{equation}
	Observe that, by using the reflection formula, one gets
	\begin{equation}
		\label{eq2.42}
		\left|\frac{1}{\GammaF{is - \ell} (k - \ell + i s)}\right| \le \left|\frac{\GammaF{\ell + 1} \sin{\pi (k - \ell + i s)}}{\pi(k-\ell + is)}\right| \le \ell! e^{\pi |s|},
	\end{equation}
	and thus~\eqref{eq:psi_bound_eq1} can be bounded as
	\begin{equation}
		\label{eq:psi_bound_2}
		\left|\Phi_\ell^{(\delta)}(u) \Psi_k(u)\right| \le C e^{-\frac{\delta \ell^2}{2}}.
	\end{equation}

	At the same time, notice that
	\begin{equation}
		\label{eq2.56}
		\left|\Phi_k(x) \Psi_\ell^{(\delta)}(y)\right| \le \frac{1}{k!} e^{-\frac{t k^2}{2} - x k } \intl_{-\infty}^{+\infty} \frac{e^{- \frac{(t+\delta) s^2}{2}}}{|\GammaF{is} (\ell+i s)|} \frac{ds}{2\pi} \le \frac{C}{k!} e^{-\frac{t k^2}{2} - x k},
	\end{equation}
	for some constant~$C>0$, uniformly in~$\delta > 0$ for~$\delta$ small enough, in $\ell \ge 0$, and in~$y \in \R$. Having obtained both \eqref{eq:psi_bound_2} and~\eqref{eq2.56}, we see that in~\eqref{eq2.39} the $u$-integral can be exchanged with the sum,
	\begin{equation}
		I_{\delta, \epsilon}(x,y) = \suml_{k,\ell=0}^\infty \Phi_k(x)  \Psi_\ell^{(\delta)}(y) \intl_{-\infty}^{+\infty} \Phi_{\ell}^{(\delta)}(u) \Psi_k(u) e^{-\frac{\epsilon u^2}{2}} \, du.
	\end{equation}

	Our next goal is to prove
	\begin{equation}
		\label{eq2.58}
		\liml_{\epsilon \to +0} I_{\delta, \epsilon} = K_\delta(x,y) \df \suml_{k=0}^\infty  \Phi_k^{(\delta)}(x) \Psi_k^{(\delta)}(y) = \suml_{k=0}^\infty  \Phi_k(x) \Psi_k^{(\delta)}(y) e^{-\frac{\delta k^2}{2}}.
	\end{equation}
	By evaluating the Gaussian integral in~$u$, we see that
	\begin{equation}
		\begin{aligned}
			\intl_{-\infty}^{+\infty} \Phi_{\ell}^{(\delta)}(u) \Psi_k(u) e^{-\frac{\epsilon u^2}{2}} \, du &= \frac{(-1)^k}{\ell!} e^{-\frac{\delta \ell^2}{2}} \intl_{-\infty}^{+\infty} \intl_{-\infty}^{+\infty} \frac{e^{- \frac{t s^2}{2} - is (u + t \ell)}}{\GammaF{is-\ell} (k-\ell+i s)} \frac{e^{-\frac{\epsilon u^2}{2}}}{2 \pi} du\, ds\\
			&=\frac{(-1)^k}{\ell!} e^{-\frac{\delta \ell^2}{2}} \intl_{-\infty}^{+\infty} \frac{e^{- \frac{t s^2}{2} - i s t \ell}}{\GammaF{is-\ell} (k-\ell+i s)} \frac{e^{-\frac{s^2}{2\epsilon}}}{\sqrt{2\pi\epsilon}}\, ds.
		\end{aligned}
	\end{equation}

	The sequence~$\left\{\frac{e^{-\frac{s^2}{2\epsilon}}}{\sqrt{2\pi\epsilon}}\right\}_{\epsilon>0}$ is a delta-sequence acting on a function continuous at~$s=0$. Therefore,
	\begin{equation}
		\label{eq2.48}
		\liml_{\epsilon \to +0} \intl_{-\infty}^{+\infty} \Phi_{\ell}^{(\delta)}(u) \Psi_k(u) e^{-\frac{\epsilon u^2}{2}} \, du = \frac{(-1)^k}{\ell!}e^{-\frac{\delta \ell^2}{2}} \liml_{s \to 0} \frac{e^{-\frac{ts^2}{2} - i s t \ell}}{\GammaF{is - \ell}(k-\ell + is)} = \delta_{k, \ell} e^{-\frac{\delta \ell^2}{2}}.
	\end{equation}
	Moreover, by using~\eqref{eq2.42} again, one derives 
	\begin{equation}
		\left|\intl_{-\infty}^{+\infty} \Phi_{\ell}^{(\delta)}(u) \Psi_k(u) e^{-\frac{\epsilon u^2}{2}} \, du \right| \le e^{-\frac{\delta \ell^2}{2}} \intl_{-\infty}^{+\infty} \frac{e^{-\frac{1}{2}(t+\frac{1}{\epsilon}) s^2 + \pi |s|}}{\sqrt{2 \pi \epsilon}}\, ds \le C e^{-\frac{\delta \ell^2}{2}},
	\end{equation}
	where~$C>0$ does not depend on~$\epsilon>0$ for~$\epsilon$ small enough. Together with~\eqref{eq2.56}, this justifies the interchange of~$\suml_{k,\ell =0}^\infty$ with~$\liml_{\epsilon \to +0}$, which immediately leads to~\eqref{eq2.58}, in view of~\eqref{eq2.48}.

	The final step is to apply the dominated convergence theorem to obtain~$K_\delta(x,y) \to K(x,y)$, as~$\delta \to +0$, and to pass to the limit~$\delta \to +0$ in~\eqref{eq2.58}, recalling~\eqref{eq2.38}. This yields the desired identity
	\begin{equation}
		I(x,y) = K(x,y),
	\end{equation}
	and the proof is complete.
\end{proof}

As soon as the variance formula is available, we can proceed further. Define
\begin{equation}
	\label{eq:rho}
	\rho(s) = \suml_{\lambda \in \Lambda_t} e^{-2 \pi \lambda s} \left[1-\left|s-\frac{t}{2\pi}\lambda\right|\right]^+,
\end{equation}
and
\begin{equation}
	\label{eq:rhoa}
	\rho_a(s) =\frac{4}{t} \suml_{\substack{\lambda_1,\lambda_2 \in \Lambda_t \\ \lambda_1 \ne \lambda_2}} \frac{ e^{\frac{t \lambda_2}{2} (\lambda_1 - \lambda_2) - \pi (\lambda_1 + \lambda_2) s}}{(\lambda_1 - \lambda_2)^2} \sinh{\left(\pi(\lambda_1 - \lambda_2) \left[1-\left|s-\frac{t}{2\pi}\lambda_1\right|\right]^+\right)} \cos{(\lambda_1-\lambda_2)a},
\end{equation}
where~$\Lambda_t = \frac{2\pi}{t} \Z$ is the lattice and~$[\cdot]^+ = \cdot \vee 0$ is the positive part of a number.

We shall derive a simple second-moment condition under which a generic point process contains infinitely many particles, almost surely.
\begin{prop}
	\label{prop:infnum}
	Let~$\mathcal{X}$ be a point process, and let~$\{A_n\}_{n \in \N}$ be an increasing sequence of sets~$A_1 \subset A_2 \subset \dots \subset A$ such that~$A \df \bigcup\limits_{n \in \N} A_n$. Suppose that for every~$n \in \N$ one has~$\mexp{(\#_{A_n}(\mathcal{X}))^2}<\infty$ and
	\begin{equation}
		\label{prop:infnumb:eq1}
		\mexp{\#_{A_n}(\mathcal{X})} \underset{n \to \infty}{\longrightarrow} \infty, \quad \frac{\var{\#_{A_n}(\mathcal{X})}}{(\mexp{\#_{A_n}(\mathcal{X})})^2} \underset{n \to \infty}{\longrightarrow} 0.
	\end{equation}
	Then,
	\begin{equation}
		\label{eq:prop:proof_claim}
		\prob{\#_{A}(\mathcal{X})=\infty} = 1.
	\end{equation}
\end{prop}
\begin{proof}
	Fix~$M>0$, and write
	\begin{equation}
		\prob{\#_{A}(\mathcal{X}) < M} \le \prob{\#_{A_n}(\mathcal{X}) < M}  \le \prob{ |\#_{A_n}(\mathcal{X}) - \mexp{\#_{A_n}(\mathcal{X})}| > \mexp{\#_{A_n}(\mathcal{X})} - M}.
	\end{equation}
	The first assumption from~\eqref{prop:infnumb:eq1} ensures that for~$n$ large enough~$\mexp{\#_{A_n}(\mathcal{X})} - M > 0$, and we can apply Chebyshev's inequality, which yields
	\begin{equation}
		\prob{\#_{A}(\mathcal{X}) < M} \le \frac{\var{\#_{A_n}(\mathcal{X})}}{\left(\mexp{\#_{A_n}(\mathcal{X})} - M\right)^2}.
	\end{equation}
	Passing to the limit~$n \to \infty$ and using the second assumption from~\eqref{prop:infnumb:eq1} shows that
	\begin{equation}
		\prob{\#_{A}(\mathcal{X}) < M} =0.
	\end{equation}
	Since~$M>0$ was arbitrary, \eqref{eq:prop:proof_claim} follows. 
\end{proof}

Our first main result is the following theorem.

\begin{theorem}
	\label{thm1}
	The critical process~$\crit$ has the following properties:
	\begin{enumerate}
		\item[(1)] For~$a \in \R$, one has $\prob{\#_{[a,+\infty)}(\crit) < \infty}=1$, and~$\prob{\#_{(-\infty,a)}(\crit) = \infty} = 1$;
		\item[(2)] The process~$\crit$ is intrinsically non-Hermitian;
		\item[(3)] The following asymptotics of the mean and the variance hold
			\begin{align}
				\label{eq:th1_mean}
				\mexp{\#_{[a,+\infty)}(\crit)} &= \frac{|\phi(a)|}{t}\left(1+O\Bigg(\frac{\log^3{|a|}}{|a|}\Bigg)\right),\\
				\label{eq:th1_var}
				\var{\#_{[a,+\infty)}(\crit)} &= \frac{1}{2\pi^2} \intl_0^{+\infty} \left(\frac{1-\rho(s)}{s^2} + \frac{\rho_{\phi(a)}(s)}{s}\right)\, ds + O\Bigg(\frac{\log^3{|a|}}{|a|}\Bigg),
			\end{align}
			as~$a \to -\infty$, where the auxiliary function~$\phi(a)$ is given by~$\phi(a) = a + \log{\frac{|a|}{t}}$, and the functions~$\rho$ and~$\rho_a$ are defined in~\eqref{eq:rho} and~\eqref{eq:rhoa}, respectively.
	\end{enumerate}
\end{theorem}
\begin{remark}
	The fact that~$\#_{[a,+\infty)}(\crit) < + \infty$ with probability one is known (see S.~Berezin and E.~Strahov~\cite{BerezinStrahov}), and can alternatively be deduced directly from Lemma~\ref{lemma2}. We only include it in the statement for the sake of completeness. By contrast, the property~$\#_{(-\infty,a)}(\crit) = \infty$ with probability one, although heuristically anticipated, is not immediate and requires knowledge of the asymptotic behavior of second-moments. The classical theorem of A.~Soshnikov~\cite[Theorem~4]{Soshnikov} states that a Hermitian determinantal point process has infinitely many particles in a given set, almost surely, if and only if the expected number of particles in this set is infinite. In one direction this is always true: if the number of particles is infinite almost surely, then the expected number of particles has to be infinite, and the process need not even be determinantal. However, the converse is specific to Hermitian processes and thus cannot be applied in our setting. The following example shows that the restriction is not merely technical. 
\end{remark}
\begin{example}
	A determinantal point process that has finitely many particles almost surely, yet the mean number of particles is infinite, can be constructed in the following way. Proposition~2.9 from A.~Poinas~\cite{Poinas} suggests one consider the following $L$-matrix of size~$n \times n$, $n \ge 2$,
	\begin{equation}
		L_{n}(c) = \begin{pmatrix}
			0 & -1 & 0 & \cdots & 0\\
			\vdots & \ddots & \ddots & \ddots & \vdots\\
			\vdots & &\ddots & \ddots & 0\\
			0 & \cdots & \cdots & 0 & -1\\
			c & 0 & \cdots& \cdots & 0
		\end{pmatrix},
	\end{equation}
	where~$c>0$. Note that all its non-trivial principal minors vanish except for~$\det{L_n}=c$. Therefore, this matrix generates a determinantal process ($L$-ensemble) on a set of~$n$ particles, in which either all~$n$ particles appear at once, with probability~$p=\frac{c}{1+c}$, or none of them do, with the complementary probability~$1-p = \frac{1}{1+c}$. The corresponding correlation kernel (matrix) is easy to find,
	\begin{equation}
		K_n(p) = L_n(c) (I+L_n(c))^{-1} = \begin{pmatrix}
			p & p-1 & \cdots & p-1 \\
			\vdots & \ddots & \ddots & \vdots \\
			\vdots &  & \ddots & p-1 \\
			p & \cdots & \cdots & p
		\end{pmatrix}.
	\end{equation}
	Now, partition~$\N$ in the following way,
	\begin{equation}
		\N = \bigcup\limits_{n=1}^{\infty} A_n,\quad A_n = \left\{\frac{n(n-1)}{2}+1,\ldots,\frac{n(n-1)}{2} + n \right\},
	\end{equation}
	and define~$\mathcal{X}$ to be a determinantal point process on~$\conf{\N}$ such that each cluster of particles~$A_n$ is present independently of the others, and necessarily in full, with probability~$p_n=\frac{1}{n^2}$. Clearly, the (infinite) correlation matrix will be block diagonal,
	\begin{equation}
		K = \mathrm{diag}\{1, K_2(p_2),K_3(p_3),\ldots \}.
	\end{equation}
	By the Borel--Cantelli lemma, as~$\suml_{n=1}^\infty \frac{1}{n^2} < \infty$, the overall number of particles is finite almost surely. However,
	\begin{equation}
		\mexp{\#_{\N}(\mathcal{X})} = \mathrm{tr}(K) = \suml_{n=1}^\infty \frac{1}{n} = \infty.
	\end{equation}
	Note that~$K$ is non-Hermitian, and it follows that~$\mathcal{X}$ must be intrinsically non-Hermitian.
\end{example}
\begin{remark}
	\label{rem1.7}
	For further convenience, we list some properties of the auxiliary function~$\phi(x) = x + \log{\frac{|x|}{t}}$. Clearly, for~$x\le-2$
	\begin{equation}
		\label{eq1.16}
		\phi'(x) = 1+ \frac{1}{x} \in \left[\frac{1}{2},1\right).
	\end{equation}
	Hence, the inverse function~$\phi^{-1}$ exists, and one finds the expansion
	\begin{equation}
		\label{eq:dxphiinv}
		\frac{d}{dx} \phi^{-1}(x) = 1 + O\left(\frac{1}{x}\right), \quad x \to -\infty.
	\end{equation}
	The formula~\eqref{eq1.16} implies that~$\left|\frac{d}{dx} \phi^{-1}(x)\right| \le 2$, and thus
	\begin{equation}
		\label{eq1.18}
		\frac{1}{2}|x-y| \le |\phi(x)-\phi(y)| \le |x-y|, \quad x,y \le -2.
	\end{equation}
	This will allow us, whenever convenient, to replace~$|\phi(x)-\phi(y)|$ with $|x-y|$, and the other way around.
\end{remark}

\begin{remark}
	As part of the proof, we will show that the integral in~\eqref{eq:th1_var} is absolutely convergent. Since~$\rho_a(s)$, as a function of~$a$, is periodic with period~$t$, and the integral over this period vanishes, 
	\begin{equation}
		\intl_{0}^{t} \rho_a(s) \, da = 0,
	\end{equation}
	up to a change of variables~$a \mapsto \phi^{-1}(a)$ the asymptotics of variance decomposes into a constant part and a $t$-periodic, oscillatory part. The overall variance stays bounded, so the saturation phenomenon takes place. The mechanism behind it will be indicated in the proof. 
\end{remark}

The essential ingredients of the proof of Theorem~\ref{thm1} are Proposition~\ref{prop1.1} from above and Lemma~\ref{lemma2} together with Lemma~\ref{lemma3} from Section~\ref{sec:aux}. We are going to postpone proving Claim (3) until Section~\ref{sec:proof_thm1}, as it requires a more delicate argument, and present a proof of the remaining claims below.

\begin{proof}[Proof of Theorem~\ref{thm1}: Claims (1) and (2)]
	The standard argument with Markov's inequality yields that the number of particles in~$[a,+\infty)$ is finite almost surely, since
	\begin{equation}
		\mexp{\#_{[a,+\infty)}(\crit)} = \intl_{a}^{+\infty} K(x,x)\, dx < +\infty
	\end{equation}
	by Lemma~\ref{lemma2}. In view of this claim, to prove $\prob{\#_{(-\infty,a)}(\crit) = \infty} = 1$, it is enough to establish
	\begin{equation}
		\prob{\#_{\R}(\crit) = \infty} = 1.
	\end{equation}
	This relies on the asymptotics~\eqref{eq:th1_mean} and~\eqref{eq:th1_var}, which will be established independently in Section~\ref{sec:proof_thm1}, and follows from Proposition~\ref{prop:infnum} by taking~$A_n=[-n,+\infty)$. 

	To prove Claim (2), recall that the second correlation function~$\varrho_2(x,y)$ is given by
	\begin{equation}
		\varrho_2(x,y) \df \varrho_1(x)\varrho_1(y)-K(x,y)K(y,x),
	\end{equation}
	where~$\varrho_1(x) = K(x,x)$. Integrating it over disjoint bounded sets~$C$ and~$D$ yields
	\begin{equation}
		\label{eq1.21}
		\mexp{\#_C(\crit) \#_D(\crit)} - \mexp{\#_C(\crit)} \mexp{\#_D(\crit)} = -\intl_{C \times D} K(x,y) K(y,x)\, dx dy.
	\end{equation}
	Observe that the left-hand side is \textit{intrinsic} and only depends on~$\Law{(\crit)}$, and not on the particular choice of the kernel or the reference measure. Hence, if~$K(x,y)$ was Hermitian, $K(x,y)=\overline{K(y,x)}$, the right-hand side, and thus the left-hand side, would be negative or zero. Therefore, to arrive at a contradiction, it is sufficient to construct the sets~$C$ and~$D$ in such a way that~$K(x,y)K(y,x)<0$ for~$x \in C$ and~$y \in D$. 

	Plug~$x_n(\delta) \df \phi^{-1}(\delta-2 tn)$ and~$y_n(\delta) \df \phi^{-1}(\delta - 4 tn)$ into Lemma~\ref{lemma3}, and assume that~$n \in \N$ is large enough. This gives us
	\begin{equation}
		\label{eq:proof_intr_nonHerm_eq1}
		\begin{aligned}
			K(x_n(\delta),y_n(\delta))K(y_n(\delta),x_n(\delta)) = \frac{1}{t^2} &\left(\suml_{\lambda \in \Lambda_t} e^{-\frac{t\lambda^2}{2}  + i \lambda \delta} \frac{\sin{(i \pi \lambda)}}{i\pi \lambda + 2\pi n} + O\left(\frac{\log^2{n}}{n^2}\right)\right)\\
			\times &\left(\suml_{\lambda \in \Lambda_t} e^{-\frac{t\lambda^2}{2} + i \lambda \delta} \frac{\sin{(i \pi \lambda)}}{i\pi \lambda-2 \pi n}+O\left(\frac{\log^2{n}}{n^2}\right)\right).
		\end{aligned}
	\end{equation}
	Set
	\begin{equation}
		\label{eq:Theta_def}
		\Theta(\delta) = \suml_{\lambda \in \Lambda_t} e^{-\frac{t\lambda^2}{2} + i \lambda \delta} \sin{ (i \pi \lambda)}.
	\end{equation}
	Since
	\begin{equation}
		\left|\frac{1}{i\pi\lambda \pm 2\pi n} \mp \frac{1}{2\pi n}\right| \le \frac{|\lambda|}{4\pi n^2},
	\end{equation}
	one has
	\begin{equation}
		\suml_{\lambda \in \Lambda_t} e^{-\frac{t\lambda^2}{2}  + i \lambda \delta} \frac{\sin{(i \pi \lambda)}}{i\pi \lambda \pm 2\pi n} =\pm\frac{1}{2 \pi n} \Theta(\delta)+ O\left(\frac{1}{n^2}\right), \quad n \to \infty.
	\end{equation}
	We obtain
	\begin{equation}
		\label{eq1.25}
		n^2 K(x_n(\delta),y_n(\delta))K(y_n(\delta),x_n(\delta)) = -\frac{1}{(2 \pi t)^2} \Theta^2(\delta) + O\left(\frac{\log^2{n}}{n} \right)\underset{n \to \infty}{\longrightarrow} -\frac{1}{(2 \pi t)^2} \Theta^2(\delta).
	\end{equation}

	By changing~$\lambda \mapsto - \lambda$, it is easy to see that~$\Theta(\delta) = \overline{\Theta(\delta)} \in \R$, $\Theta(-\delta) = -\Theta(\delta)$, and~$\Theta(0)=0$. Differentiating with respect to~$\delta$,
	\begin{equation}
		\Theta'(\delta) = - \frac{4 \pi}{t} \suml_{k=1}^{\infty} k e^{-\frac{2\pi^2 k^2}{t}} \cos{\frac{2 \pi k \delta}{t}} \sinh{\frac{2 \pi^2 k}{t}},
	\end{equation}
	we find that~$\Theta'(0)$ cannot vanish, as a sum of positive terms must be positive. Therefore, there exists~$\delta_0>0$ such that~$\Theta(\delta_0) \ne 0$.

	Now, by~\eqref{eq1.25} choose~$n_0$ such that
	\begin{equation}
		K(x_{n_0}(\delta_0),y_{n_0}(\delta_0))K(y_{n_0}(\delta_0),x_{n_0}(\delta_0)) \le - \frac{\Theta^2(\delta_0)}{2(2 \pi t n_0)^2} <0.
	\end{equation}
	Since~$x_{n_0}(\delta_0) \ne y_{n_0}(\delta_0)$ and~$K(x,y)$ is continuous, there exist disjoint intervals~$C \ni x_{n_0}(\delta_0)$ and $D \ni y_{n_0}(\delta_0)$ such that
	\begin{equation}
		K(x,y)K(y,x) < 0,\quad x \in C,\ y \in D,
	\end{equation}
	which leads to the contradiction and concludes the proof.
\end{proof}

\subsection{Number rigidity}
\label{sec:numreg}
Recall that a \textit{simple point process}~$\mathcal{X}$ with a state space~$E \subset \R^n$ is called \textit{(number) rigid} if and only if for any bounded Borel set~$D \subset E$, the point counter~$\#_D(\mathcal{X})$ is measurable with respect to the completed $\sigma$-algebra~$\overline{\sigma(\mathcal{X}|_{D^c})}$ generated by~$\mathcal{X}$ restricted to the complement~$D^c$ of~$D$. The notion of rigidity in its present form is due to S.~Ghosh and Y.~Peres~\cite{Ghosh, GhoshPeres}, however the results that are in essence those of rigidity had been known before (e.g., see A.~E.~Holroyd and T.~Soo~\cite{HolroydSoo}).  We will establish a slightly stronger, \textit{one-sided} version of this property, which implies the usual rigidity. This strengthening is appropriate for processes that have only finitely many particles in a semi-infinite interval, almost surely. This type of rigidity is known for the classical Airy determinantal point process, thanks to A.~I.~Bufetov~\cite[Proposition 3.2]{Bufetov}. Now, we turn to another of our main results.

\begin{theorem}
	\label{theorem2}
	For every~$a \in \R$, the counting statistic~$\#_{[a,+\infty)}(\crit)$ is measurable with respect to the sigma-algebra~$\overline{\sigma(\crit|_{(-\infty,a)})}$ complete under~$\Law{(\crit)}$. 
\end{theorem}

The sufficient condition of rigidity, due to S.~Ghosh and Y.~Peres, extends to one-sided rigidity straightforwardly and dictates that one fix an arbitrary~$a \in \R$ and find a sequence of bounded Borel functions~$f_{T}$ indexed by~$T>0$, with~$f_{T}=1$ on~$[a,+\infty)$ and such that
\begin{equation}
	\var{\suml_{x \in \crit} f_{T}(x)} \underset{T \to + \infty}{\longrightarrow} 0.
\end{equation}
Proposition~\ref{prop1.1} allows us to express the variance in a convenient form, and Lemma~\ref{lemma2} from Section~\ref{sec:aux} supplies the necessary bounds to control the kernel. This makes it possible to adapt a result of A.~I.~Bufetov~\cite{Bufetov} for Hermitian kernels to our setting.

\begin{proof}[Proof of Theorem~\ref{theorem2}]	
	Fix~$a \in \R$. Our goal is to construct~$f_T$ as described above. Assume that~$T>0$ is large, and take any~$R \in (|a|, T)$ and fix it. Consider
	\begin{equation}
		\label{eq:test_fun}
		f_T(x) = \left\{ 
			\begin{aligned}
				&1, && x \ge -R,\\
				&1-\frac{\log^+\!{(|x|-R)}}{\log{(T-R)}}, && -T \le x \le -R\\
				&0, && x \le -T,
			\end{aligned}
		\right.
	\end{equation}
	where~$\log^+{x} = \log{(x \vee 1)}$. Clearly, $f_T$ satisfies the conditions~\eqref{prop1.1:cond} of Proposition~\ref{prop1.1}.

	Writing out the variance, and noticing the symmetry, we observe that it is enough to prove
	\begin{enumerate}
		\item[a)] $I_1(T) \df \intl_{-R}^{+\infty} \intl_{-\infty}^{-R} (f_T(x)-f_T(y))^2 |K(x,y) K(y,x)| \, dx dy \underset{T \to + \infty}{\longrightarrow} 0$; 
	\item[b)] $I_2(T) \df \intl_{-T}^{-R} \intl_{-\infty}^{-R} (f_T(x)-f_T(y))^2 |K(x,y) K(y,x)| \, dx dy \underset{T \to + \infty}{\longrightarrow} 0$.
	\end{enumerate}

\noindent \textbf{a)} Plug in the expression~\eqref{eq:test_fun} into the definition of~$I_1(T)$. This leads to the following splitting of the double integral
\begin{equation}
	I_1(T) = I_{1,1}(T) + I_{1,2}(T),
\end{equation}
where
\begin{equation}
	I_{1,1}(T) = \intl_{-R}^{+\infty} \intl_{-\infty}^{-T} |K(x,y) K(y,x)|\, dx dy
\end{equation}
and
\begin{equation}
	I_{1,2}(T) = \intl_{-R}^{+\infty} \intl_{-T}^{-R} \left(\frac{\log^+\!{(|y|-R)}}{\log({T-R)}}\right)^2 |K(x,y) K(y,x)| \, dx dy.
\end{equation}

From Lemma~\ref{lemma2}, we have
\begin{equation}
	|I_{1,1}(T)| \le C \intl_{-R}^{+\infty} \intl_{-\infty}^{-T} \frac{(1+x^2) e^{-x}}{(1+x-y)^2} \, dx dy \underset{T \to +\infty}{\longrightarrow} 0,
\end{equation}
following from the convergence of the integral and thus the vanishing of its tail. Further,
\begin{equation}
	|I_{1,2}(T)| \le C \intl_{-R}^{+\infty} \intl_{-\infty}^{-R} \left(\frac{\log^+\!{(|y|-R)}}{\log{(T-R)}}\right)^2 \frac{(1+x^2) e^{-x}}{(1+x-y)^2} \, dx dy \underset{T \to +\infty}{\longrightarrow} 0,
\end{equation}
following from the convergence of the integral and the vanishing of~$1/\log{(T-R)}$ in the limit. Hence, $I_1(T) \to 0$ as~$T \to +\infty$, and we are done with this case.
\\[1ex]
\noindent \textbf{b)} Notice that
\begin{equation}
	\left|\log^+\!{(|x|-R)} - \log^+\!{(|y|-R)}\right| \le C \left|\log{|x|} - \log{|y|}\right|.
\end{equation}
For~$ x, y \in [-T,-R]$, we find
\begin{equation}
	|f_T(x)-f_T(y)| = \left|\frac{\log^+\!{(|x|-R)} - \log^+\!{(|y|-R)}}{\log{(T-R)}}\right| \le \frac{C}{\log{(T-R)}}|\log{|x|} - \log{|y|}|.
\end{equation}
For~$x \in [-T,-R]$ and~$y \in (-\infty,-T)$, we obtain the same inequality in a slightly different way, 
\begin{equation}
	\begin{aligned}
		0 \le f_T(x)-f_T(y) &= 1 - \frac{\log^+\!{(|x|-R)}}{\log{(T-R)}} \le 1 - \frac{\log^+\!{(|x|-R)}}{\log{(T-R)}} -\left(1 - \frac{\log^+\!{(|y|-R)}}{\log{(T-R)}}\right)\\
		& = \left|\frac{\log^+\!{(|x|-R)} - \log^+\!{(|y|-R)}}{\log{(T-R)}}\right| \le \frac{C}{\log{(T-R)}}|\log{|x|} - \log{|y|}|.
	\end{aligned}
\end{equation}

Applying Lemma~\ref{lemma2} once more leads to
\begin{equation}
	\begin{aligned}
		|I_2(T)| \le &\frac{C}{\log^2\!{(T-R)}} \intl_{-T}^{-R} \intl_{-\infty}^{-R} \left(\frac{\log{|x|} - \log{|y|}}{x-y} \right)^2\, dx dy\\
		&= \frac{C}{\log^2\!{(T-R)}} \intl_R^T \intl_R^{+\infty} \left(\frac{\log{x} - \log{y}}{x-y} \right)^2 \, dx dy.
	\end{aligned}
\end{equation}
Introducing the new variable~$s=y/x$ and extending the integral in~$s$ to the full half-line yield
\begin{equation}
	|I_2(T)| \le \frac{C}{\log^2\!{(T-R)}} \intl_R^T \frac{dx}{x} \intl_0^{+\infty} \left(\frac{\log{s}}{s-1}\right)^2\, ds \underset{T \to +\infty}{\longrightarrow} 0.
\end{equation}
The $s$-integral is convergent, and the $x$-integral only contributes~$O(\log{T})$, which is dominated by~$\log^2\!{(T-R)}$. We are done with this case as well, and the theorem is established.
\end{proof}

\subsection{Critical bulk process}
By discarding the gauge factor in~\eqref{eq:lemma1.11_asympt} of Lemma~\ref{lemma3} and taking a scaling limit, one obtains Theorem~3.3 of D.-Z.~Liu, D.~Wang, and Y.~Wang~\cite{LiuWangWang}, which we reformulate in a slightly different form.
\begin{theorem}
	The following convergence in law of determinantal point processes holds.
	\begin{equation}
		\crit + t \lfloor e^{t n}\rfloor \overset{\mathrm{Law}}{\underset{\N \ni n \to \infty}{\longrightarrow}} \critb,
	\end{equation}
	where~$\lfloor \cdot \rfloor$ stands for the integer part and the process~$\critb$ is generated by the kernel~\eqref{eq:kern_bulk}.

\end{theorem}
With~\eqref{eq:lemma1.11_asympt} in mind, the proof becomes an elementary exercise and is omitted. Below we show that many results stated for~$\crit$ also hold for~$\critb$, with only routine modifications. In fact, the proofs become simpler because one does not have to keep track of the error terms; consequently, the asymptotics improve, too.

\begin{prop}
	\label{prop1.15}
	Let~$\critb$ be the critical bulk process, given by the kernel~$\hat{K}(x,y)$ from~\eqref{eq:kern_bulk}. Then, $\hat{K}(x,y)$ is reproducing, 
	\begin{equation}
		\label{prop1.15:repr}
		\intl_{-\infty}^{+\infty} \hat{K}(x,u) \hat{K}(u,y) \, du = \hat{K}(x,y),
	\end{equation}
	and Proposition~\ref{prop1.1} holds for~$\critb$.
\end{prop}
\begin{proof}
	A straightforward bound
	\begin{equation}
		\left|e^{-\frac{t \lambda^2}{2} + i \lambda x} \frac{\sin{\left(\frac{\pi}{t} (x - y) + i \pi \lambda\right)}}{\frac{\pi}{t} (x - y) + i \pi \lambda}\right| \le \frac{C e^{-\epsilon \lambda^2}}{1+|x-y|}
	\end{equation}
	implies
	\begin{equation}
		\label{eq:crit_bound}
		|\hat{K}(x,y)| \le \frac{C}{1+|x-y|}, \quad C>0,
	\end{equation}
	making the integral in~\eqref{prop1.15:repr} absolutely convergent. Substituting~\eqref{eq:kern_bulk} into the left-hand side of~\eqref{prop1.15:repr} and applying Fubini's theorem, we obtain
	\begin{equation}
		\begin{aligned}
			\intl_{-\infty}^{+\infty} \hat{K}(x,u) \hat{K}(u,y) \, du &= \frac{1}{t^2} \intl_{-\infty}^{+\infty} \suml_{\lambda,\mu \in \Lambda_t} e^{-\frac{t (\lambda^2+\mu^2)}{2} + i (\lambda x - \mu u)} \frac{\sin{\left(\frac{\pi}{t} (x - u) + i \pi \lambda\right)}}{\frac{\pi}{t} (x - u) + i \pi \lambda}\frac{\sin{\left(\frac{\pi}{t} (u - y) - i \pi \mu\right)}}{\frac{\pi}{t} (u - y) - i\pi \mu} \, du=\\
			&=\frac{1}{t^2}\suml_{\lambda,\mu \in \Lambda_t} e^{-\frac{t (\lambda^2+\mu^2)}{2}+i\lambda x} \intl_{-\infty}^{+\infty} \frac{\sin{\left(\frac{\pi}{t} (x - u) + i \pi \lambda\right)}}{\frac{\pi}{t} (x - u) + i \pi \lambda} \overline{e^{i \mu u}  \frac{\sin{\left(\frac{\pi}{t} (u - y) + i\pi \mu\right)}}{\frac{\pi}{t} (u - y) + i \pi\mu}} \, du.
		\end{aligned}
	\end{equation}
	Recognizing a Fourier transform in~\eqref{eq:sin_kern_int} and using Plancherel's formula lead to
	\begin{equation}
		\frac{1}{t^2} \intl_{-\infty}^{+\infty}  \frac{\sin{\left(\frac{\pi}{t} (x - u) + i \pi \lambda\right)}}{\frac{\pi}{t} (x - u) + i \pi \lambda} \overline{e^{i \mu u}  \frac{\sin{\left(\frac{\pi}{t} (u - y) + i\pi \mu\right)}}{\frac{\pi}{t} (u - y) + i \pi\mu}} \, du = \frac{\delta_{\mu,0}}{t} \frac{\sin{\left(\frac{\pi}{t} (x - y) + i\pi \lambda\right)}}{\frac{\pi}{t} (x - y) + i\pi \lambda},
	\end{equation}
	and thus~\eqref{prop1.15:repr} follows. The rest of the proof copies the argument from the proof of Proposition~\ref{prop1.1}.
\end{proof}

\begin{theorem}
	\label{thm1_bulk}
	The critical bulk process~$\critb$ has the following properties:
	\begin{enumerate}
		\item[(1)] For~$a \in \R$, one has $\prob{\#_{[a,+\infty)}(\critb) < \infty}=\prob{\#_{(-\infty,-a]}(\critb) < \infty}=0$;
		\item[(2)] The process~$\critb$ is intrinsically non-Hermitian;
		\item[(3)] Let~$\gamma \in \R$. The following asymptotics of the mean and the variance take place
			\begin{align}
				\label{eq:th1bulk_mean}
				\mexp{\#_{[a,\gamma]}(\critb)} &= \frac{|a|}{t}\left(1+O\Bigg(\frac{1}{|a|}\Bigg)\right),\\
				\label{eq:th1bulk_var}
				\var{\#_{[a,\gamma]}(\critb)} &= \frac{1}{\pi^2} \intl_0^{+\infty} \left(\frac{1-\rho(s)}{s^2} + \frac{\rho_{a}(s) + \rho_{\gamma}(s)}{2s}\right)\, ds + O\Bigg(\frac{1}{|a|}\Bigg),
			\end{align}
			as~$a \to -\infty$. The functions~$\rho(s)$ and~$\rho_a(s)$ are the same as in~\eqref{eq:rho} and~\eqref{eq:rhoa}.
	\end{enumerate}
\end{theorem}
\begin{remark}
	\label{rem:inf_bulk}
	Note that, unlike~$\crit$, the critical bulk process~$\critb$ has infinitely many particles in the right half-line, almost surely. 
\end{remark}
\begin{remark}
	Observe that the same phenomenon of variance saturation, established for~$\crit$, also takes place for~$\critb$. It will be clear from the proof that the mechanism behind this is exactly the same.	

\end{remark}
Once the asymptotics in Claim (3) have been established, Claim (1) follows from Proposition~\ref{prop:infnum} in the same manner as in the proof of Theorem~\ref{thm1}. Claim (2) has essentially been established in the proof of Theorem~\ref{thm1}. Indeed, the leading term in~\eqref{eq:proof_intr_nonHerm_eq1} is nothing but~$\hat{K}(\delta-2tn,\delta-4tn)\hat{K}(\delta-4tn,\delta-2tn)$. The proof of Claim~(3) will be given in Section~\ref{proof:bulk_claim3}. We will see that many of the arguments from the proof of Theorem~\ref{thm1} can be reused.

Just like~$\crit$, the critical bulk process~$\critb$ is also rigid; however, the rigidity should be understood in the usual sense for bounded Borel sets due to Remark~\ref{rem:inf_bulk}. 
\begin{theorem}
	\label{theorem1.16}
	Let~$A \subset \R$ be a bounded Borel set. The counting statistic~$\#_{A}(\critb)$ is measurable with respect to the sigma-algebra~$\overline{\sigma(\critb|_{\R \setminus A})}$ complete under~$\Law{(\critb)}$. 
\end{theorem}
The variance formula for linear statistics of~$\critb$ is established in Proposition~\ref{prop1.15}. In view of the bound~\eqref{eq:crit_bound}, the proof of Proposition~1.1 in A.~I.~Bufetov~\cite{Bufetov} carries over virtually verbatim upon setting~$\alpha=0$.

\subsection{Auxiliary facts}
\label{sec:aux}
The crucial ingredient in the arguments of the present paper is good asymptotic control of the kernel~\eqref{eq:lim_kern}, as its arguments tend to infinity in different quadrants. To separate the~$x$ and the~$y$ coordinates, we recast~$K(x,y)$ in the form~\eqref{eq:KviaAB}. We formulate the main technical result, which addresses the asymptotic behavior of~$A(x; \theta)$ and~$B(y;\theta)$ as~$|x|, |y| \to \infty$.
\begin{lemma}
	\label{lemma1}
	Let~$A(x; \theta)$ and~$B(y; \theta)$ be as in~\eqref{eq:A_and_B}, and let~$\phi$ be as in Theorem~\ref{thm1}. Then,

	\begin{enumerate}
		\item[(1)] As~$x,y \to +\infty$ one has
			\begin{equation}
				\label{eq:lemma18_claim1}
				A(x; \theta) = 1 + R^+_A(x; \theta), \quad B(y; \theta) = e^{\frac{t}{2}-(y +i \theta)} (1 + R^+_B(y; \theta)),
			\end{equation}
			where
			\begin{align}
				\label{eq1.42}
				R^+_A(x; \theta) &= O(e^{-x}), &\frac{d}{d\theta} R^+_A(x; \theta) &= O(e^{-x}),\\
				\label{eq1.43}
				R^+_B(y; \theta) &= O(e^{-y}), &\frac{d}{d\theta} R^+_B(y; \theta) &= O(e^{-y}),
			\end{align}
			uniformly in~$\theta \in [-\pi,\pi]$ and in~$t>0$ on compacts. 
		\item[(2)] As~$x,y \to -\infty$,
			\begin{equation}
				\label{lemma1:eqmm}
				\begin{aligned}
					&A(x; \theta) = &&\frac{e^{\frac{|x|}{t} + \frac{1}{2t} (\phi(x) + i \theta)^2}}{\sqrt{|x|}} \left(\vartheta_3\!\!\left(\frac{\phi(x) + i \theta}{t}\Bigg| \frac{2\pi i}{t}\right) + R^-_A(x; \theta) \right),\\
					&B(y; \theta) = &&\frac{\sqrt{|y|}}{t e^{\frac{|y|}{t} + \frac{1}{2t} (\phi(y) + i \theta)^2}} \left(1 + R^-_B(y; \theta) \right),
				\end{aligned}
			\end{equation}
			where~$\vartheta_3(z; \tau)$ is the Jacobi $\vartheta_3$-function
			\begin{equation}
				\vartheta_3(z| \tau) = \suml_{k \in \Z} e^{i \pi (\tau k^2 + 2 k z)}, \quad z \in \C, \quad \im{\tau}>0,
			\end{equation}
			and
			\begin{align}
				R^-_A(x; \theta) &= O\left(\frac{\log^2{|x|}}{|x|}\right), &\frac{d}{d\theta}R^-_A(x; \theta) &= O\left(\frac{\log{|x|}}{|x|}\right),\\
				R^-_B(y; \theta) &= O\left(\frac{\log^2{|y|}}{|y|}\right), &\frac{d}{d\theta}R^-_B(y; \theta) &= O\left(\frac{\log{|y|}}{|y|}\right),
			\end{align}
			uniformly in~$\theta \in [-\pi, \pi]$ and in~$t>0$ on compacts.
	\end{enumerate}
\end{lemma}
We will present the proof of this lemma in Section~\ref{sec:proof_lemma1} and now move to its implications.
\begin{lemma}
	\label{lemma2}
	There exists a constant~$C>0$ such that for all~$(x,y) \in \R^2$ one has
	\begin{equation}
		\label{eq1.19}
		|K(x,y)| \le C \frac{M(x) N(y)}{1 + |x-y|},
	\end{equation}
	for some non-negative measurable locally bounded functions~$M$ and~$N$ such that
	\begin{equation}
		\label{eq:prop1_asympt}
		\begin{aligned}
			&M(u) = O(u), && N(u) = O(u e^{-u}), \quad u \to +\infty\\
			&M(u) = O\left(\frac{1}{\sqrt{|u|}} e^{\frac{|u|}{t} + \frac{1}{2t} \phi^2(u)}\right), && N(u) = O(\sqrt{|u|} e^{-\frac{|u|}{t}-\frac{1}{2t}\phi^2(u)}), \quad u \to -\infty,
		\end{aligned}
	\end{equation}
	where the constant~$C$ and the~$O$-terms are uniform in~$t>0$ on compacts. Moreover, 
	\begin{equation}		
		\label{eq1.50}
		\begin{aligned}
			M(u)N(u) &= O(u^2 e^{-u}), && u \to +\infty,\\
			M(u)N(u) &= O(1), && u \to -\infty.		
		\end{aligned}
	\end{equation}
\end{lemma}
\begin{proof}
	First, extend~$\phi$ to the whole real line by
	\begin{equation}
		\phi(x) = x + \log{\frac{(-x) \vee 2}{t}},
	\end{equation}
	and observe that the bound~\eqref{eq1.18} now holds for all~$x,y \in \R$. Then, assuming that~$x \ne y$, rewrite~\eqref{eq:KviaAB} as
	\begin{equation}
		K(x,y) = \frac{1}{2\pi} \intl_{-\pi}^{\pi} A(x; \theta) B(y; \theta) \, d\theta = \frac{1}{2\pi} \intl_{-\pi}^{\pi} \tilde{A}(x; \theta) \tilde{B}(y; \theta) \, \frac{d e^{\frac{i \theta}{t} (\phi(x) - \phi(y))}}{\frac{i}{t} (\phi(x) - \phi(y))},
	\end{equation}
	where
	\begin{equation}
		\tilde{A}(x; \theta) = A(x; \theta) e^{-\frac{i \theta}{t} \phi(x)}, \quad \tilde{B}(y; \theta) = B(y; \theta) e^{\frac{i \theta}{t} \phi(y)}.
	\end{equation}
	Integrating by parts, we find that
	\begin{equation}
		\label{eq:lem1_proof_eq1.55}
		\begin{aligned}
			K(x,y) = \frac{t}{2 \pi i (\phi(x) - \phi(y))} \Bigg( &\tilde{A}(x; \theta) \tilde{B}(y; \theta) e^{\frac{i \theta}{t} (\phi(x) - \phi(y))}\Bigg|_{\theta = -\pi}^{\pi} \\
			&- \intl_{-\pi}^{\pi} e^{\frac{i \theta}{t} (\phi(x) - \phi(y))} [\tilde{A}(x; \theta) \tilde{B}(y; \theta)]'_{\theta} \, d\theta \Bigg).
		\end{aligned}
	\end{equation}

	Let~$\|\cdot \|$ denote the sup-norm in~$\theta$, and set
	\begin{equation}
		M(x) \df \|\tilde{A}(x, \cdot) \| \vee \|\tilde{A}'_{\theta}(x; \cdot)\|, \quad N(y) = \|\tilde{B}(y, \cdot) \| \vee \|\tilde{B}'_{\theta}(y; \cdot)\|.
	\end{equation}
	Expanding the $\theta$-derivative in~\eqref{eq:lem1_proof_eq1.55} and applying elementary bounds result in
	\begin{equation}
		\label{eq:lem1_proof_1.57}
		|K(x,y)| \le \frac{C}{|x-y|} M(x) N(y). 
	\end{equation}
	At the same time, we have a global bound
	\begin{equation}
		|K(x,y)| \le \frac{1}{2\pi} \intl_{-\pi}^{\pi} \|A(x; \cdot)\| \|B(y; \cdot)\| \, d\theta \le M(x) N(y),
	\end{equation}
	which together with~\eqref{eq:lem1_proof_1.57} yields~\eqref{eq1.19}. It is clear that~$C>0$ is uniform in~$t>0$ on compacts.

	We need only check the asymptotics of~$M(\cdot)$ and~$N(\cdot)$. If~$x,y \to +\infty$, we see from~\eqref{eq:lemma18_claim1} that~$\|\tilde{A}'_{\theta}(x, \cdot) \|$ and~$\|\tilde{B}'_{\theta}(y, \cdot) \|$ become dominant (since the $\theta$-derivative introduces a factor proportional to~$\phi$), which gives
	\begin{equation}
		M(x) = O(x), \quad N(y) = O(y e^{-y}),
	\end{equation}
	uniformly in~$t>0$ on compacts. Multiplying out, we obtain the first asymptotic identity in~\eqref{eq1.50}.

	If~$x,y \to -\infty$, the formula~\eqref{lemma1:eqmm} shows that the linear factor in~$\theta$ cancels out and both~$\|\tilde{A}(x, \cdot) \|$ and~$\| \tilde{A}'_\theta(x, \cdot) \|$ are of the same order, as well as~$\|\tilde{B}(y, \cdot) \|$ and~$\| \tilde{B}'_\theta(y, \cdot) \|$. We have
	\begin{equation}
		M(x) = O\left(\frac{1}{\sqrt{|x|}} e^{\frac{|x|}{t} + \frac{1}{2t} \phi^2(x)}\right), \quad N(y) = O\left(\sqrt{|y|} e^{-\frac{|y|}{t} - \frac{1}{2t} \phi^2(y)}\right),
	\end{equation}
	uniformly in~$t>0$ on compacts. Taking the product, we obtain the remaining asymptotic identity in~\eqref{eq1.50}. This completes the proof. 
\end{proof}

In the proof of Claim (3) of Theorem~\ref{thm1}, a more accurate control over the kernel is needed specifically when~$x,y \to -\infty$. In fact, exactly this behavior is responsible for the variance saturation and the infinite total number of particles, almost surely.
\begin{lemma}
	\label{lemma3}
	As~$x,y \to -\infty$, the following asymptotic expansion holds
	\begin{equation}
		\label{eq:lemma1.11_asympt}
		K(x,y) = \frac{\sqrt{|y|} e^{\frac{|x|}{t} + \frac{1}{2t}\phi^2(x)}}{t\sqrt{|x|} e^{\frac{|y|}{t} + \frac{1}{2t}\phi^2(y)}} \left(\suml_{\lambda \in \Lambda_t} e^{-\frac{t \lambda^2}{2} + i \lambda \phi(x)} \frac{\sin{\left(\frac{\pi}{t} (\phi(x) - \phi(y)) + i \pi \lambda \right)}}{\frac{\pi}{t} (\phi(x) - \phi(y)) + i \pi \lambda} + R^{--}(x,y)\right), 
	\end{equation}
	where the summation is over the lattice~$\Lambda_t = \frac{2 \pi}{t} \Z$ and 
	\begin{equation}
		R^{--}(x,y) = \frac{1}{1+|x-y|} \left(O\left(\frac{\log^2{|x|}}{|x|}\right) + O\left(\frac{\log^2{|y|}}{|y|}\right)\right).
	\end{equation}
\end{lemma}
\begin{remark}
	\label{rem:crit_bulk}
	Clearly, the leading-term sum is real.
\end{remark}

\begin{proof}
	Substituting the asymptotics~\eqref{lemma1:eqmm} from Lemma~\ref{lemma1} into~\eqref{eq:KviaAB} yields
	\begin{equation}
		\begin{aligned}
			K(x,y) = \sqrt{\left|\frac{y}{x}\right|} \frac{e^{\frac{|x|}{t} + \frac{1}{2t} \phi^2(x)}}{t e^{\frac{|y|}{t} + \frac{1}{2t} \phi^2(y)}} \intl_{-\pi}^{\pi} e^{\frac{i \theta}{t} (\phi(x) - \phi(y))}&\left(\vartheta_3\!\!\left(\frac{\phi(x) + i \theta}{t}\Bigg| \frac{2\pi i}{t}\right) +R^-_A(x; \theta)\right)\\
			&\times\left(1 + R^-_B(y;\theta)\right) \, \frac{d\theta}{2\pi}.
		\end{aligned}
	\end{equation}
	First, consider the leading term without the prefactor. Writing out the $\vartheta_3$-function and changing the summation index leads to
	\begin{equation}
		\frac{1}{2\pi} \intl_{-\pi}^{\pi} e^{\frac{i \theta}{t} (\phi(x) - \phi(y))} \vartheta_3\!\!\left(\frac{\phi(x) + i \theta}{t}\Bigg| \frac{2\pi i}{t}\right) \, d\theta = \suml_{\lambda \in \Lambda_t} e^{-\frac{t \lambda^2}{2} + i \lambda \phi(x)} \frac{\sin{\left(\frac{\pi}{t} (\phi(x) - \phi(y)) + i \pi \lambda \right)}}{\frac{\pi}{t} (\phi(x) - \phi(y)) + i \pi \lambda}.
	\end{equation}

The next step is to address the error term. Recall~\eqref{eq1.18}, and, assuming~$|x - y| > \delta>0$, write the error as
	\begin{equation}
		\begin{aligned}
			\tilde{R}(x,y) &\df \intl_{-\pi}^{\pi} e^{\frac{i \theta}{t} (\phi(x) - \phi(y))} \left(R^-_A(x; \theta)(1 + R^-_B(y; \theta)) +  \vartheta_3\!\!\left(\frac{\phi(x) + i \theta}{t}\Bigg| \frac{2\pi i}{t}\right) R^-_B(y; \theta)\right)\, \frac{d\theta}{2\pi}\\
			&=\frac{1}{2\pi} \intl_{-\pi}^{\pi} \left(R^-_A(x; \theta)(1 + R^-_B(y; \theta)) +  \vartheta_3\!\!\left(\frac{\phi(x) + i \theta}{t}\Bigg| \frac{2\pi i}{t}\right) R^-_B(y; \theta)\right)\frac{d e^{\frac{i \theta}{t} (\phi(x) - \phi(y))}}{\frac{i}{t} (\phi(x) - \phi(y))}.
		\end{aligned}
	\end{equation}
	Carrying out integrating by parts, using asymptotics of~$R^-_A$ and~$R^-_B$ and of their $\theta$-derivatives from Lemma~\ref{lemma1}, and noticing that the~$\vartheta_3$-factor, together with its~$\theta$-derivative, is bounded, we obtain
	\begin{equation}
		\label{eq1.64}
		\begin{aligned}
			&\tilde{R}(x,y) = \frac{1}{|\phi(x)-\phi(y)|} \left(O\left(\frac{\log^2{|x|}}{|x|}\right) + O\left(\frac{\log^2{|y|}}{|y|}\right)\right)\\
			&= \frac{1}{|x-y|} \left(O\left(\frac{\log^2{|x|}}{|x|}\right) + O\left(\frac{\log^2{|y|}}{|y|}\right)\right),
		\end{aligned}
	\end{equation}
	where we replaced~$|\phi(x)-\phi(y)|$ with~$|x-y|$ due to~\eqref{eq1.18}.

	If~$|x-y| \le \delta$, the situation is even easier, and the integration by parts is unnecessary. One obtains directly
	\begin{equation}
		\label{eq1.65}
		\tilde{R}(x,y) = O\left(\frac{\log^2{|x|}}{|x|}\right) + O\left(\frac{\log^2{|y|}}{|y|}\right),
	\end{equation}
	which together with~\eqref{eq1.64} yields the error term, as sought.
\end{proof}
The next sections supply proofs of the rest of our results.

\section{Remaining proofs}
\subsection{Proof of Lemma~\ref{lemma1}}
\label{sec:proof_lemma1}
\noindent \textbf{a)} We begin by proving~\eqref{eq:lemma18_claim1}. It is immediate to see from the definition~\eqref{eq:A_and_B} that, as the index of the $k$-th element in the sum grows larger, the element itself becomes exponentially smaller. Thus, the leading contribution is given by the first term, and the error is of the same order as the next term. This gives us the first formula in~\eqref{eq1.42}; taking the $\theta$-derivative, gives the second. The asymptotics of~$B(y; \theta)$ is obtained in an essentially similar manner. Shifting the contour of integration~$S_\sigma$ in the expression for~$B(y; \theta)$ in~\eqref{eq:A_and_B} over the poles of~$\GammaF{\sigma+1}$ at~$\sigma = -1, -2, \ldots$, and collecting the residues, we see that the contribution becomes exponentially smaller as we go further to the left. Thus, the leading term is given by the residue at~$\sigma=-1$, and the error is of the same order as the residue at~$\sigma=-2$. This gives the first part of the formula~\eqref{eq1.43}; taking the $\theta$-derivative, as earlier, the second. It is clear that the error terms are uniform in~$\theta \in [-\pi,\pi]$ and in~$t>0$ on compacts.
\\[1ex]
\noindent \textbf{b)} Our next goal is to prove~\eqref{lemma1:eqmm}, starting with~$B(y; \theta)$, which is simpler. Make the following change of variable~$\sigma \mapsto \sigma - \frac{\phi(y) + i \theta}{t}$ in the definition~\eqref{eq:A_and_B}, and then shift the contour to~$i \R$. We assume that~$y<0$ and~$|y|$ is large enough, so that there are no poles in our way, when shifting the contour. This leads to
\begin{equation}
	\label{eq:expr_B}
	B(y; \theta) = \GammaF{1-\frac{y}{t}} e^{\frac{y}{t} \log{\frac{|y|}{t}} - \frac{1}{2t}(\phi(y)+i \theta)^2} \intl_{-\infty}^{+\infty} g(s; y, \theta) e^{-\frac{t s^2}{2}}\, \frac{ds}{2 \pi},
\end{equation}
where
\begin{equation}
	\label{eq:gfunc}
	g(s; y, \theta) = \frac{\GammaF{is - \frac{\phi(y) + i \theta}{t} + 1}}{e^{i(s - \frac{\theta}{t})\log{\frac{|y|}{t}}} \GammaF{1-\frac{y}{t}}} e^{\frac{1}{t} \log^2{\frac{|y|}{t}}}.
\end{equation}

Using the asymptotic expansion for the~$\Gamma$-function at large argument and taking~$|s| \le \log{|y|}$, we see
\begin{equation}
	\label{eq2.4}
	\begin{aligned}
		&g(s; y,\theta) = 1 + O\left(\frac{\log^2{|y|}}{|y|}\right),\\
		& \frac{d}{d\theta} g(s; y, \theta) = O\left(\frac{\log{|y|}}{|y|}\right),
	\end{aligned}
\end{equation}
as~$y \to -\infty$.

For~$|s|> \log{|y|}$, we instead have
\begin{equation}
	\label{eq2.5}
	|g(s; y,\theta)| \le \frac{\GammaF{1 - \frac{\phi(y)}{t}}}{\GammaF{1- \frac{y}{t}}} e^{\frac{1}{t} \log^2{\frac{|y|}{t}}} \le C,
\end{equation}
for some~$C>0$ uniform in~$t>0$ on compacts, which follows from the asymptotic expansion of the $\Gamma$-functions of a large positive argument. To bound the $\theta$-derivative of~\eqref{eq:gfunc}, we recall the definition of the digamma function~$\psi(z) = \frac{\GammaFPrime{z}}{\GammaF{z}}$ and evaluate the log-derivative of~$g(s; y, \theta)$. This gives us
\begin{equation}
	\label{eq2.6}
	\left|\frac{\frac{d}{d\theta} g(s; y,\theta)}{g(s; y,\theta)}\right| \le \frac{1}{t} \left|\log{\frac{|y|}{t}} - \psi\!\left(is - \frac{\phi(y) + i \theta}{t} +1\right)\right|.
\end{equation}
Using known asymptotics of the digamma function and the bound~\eqref{eq2.5}, one finds that
\begin{equation}
	\left|\frac{d}{d\theta} g(s; y,\theta)\right| \le C |s|,
\end{equation}
for~$|s|>\log{|y|}$. Consequently, 
\begin{equation}
	\label{eq2.7}
	\begin{aligned}
		\intl_{|s|> \log{|y|}} g(s; y, \theta) e^{-\frac{t s^2}{2}}\, \frac{ds}{2 \pi} = O(e^{-\epsilon \log^2{|y|}}),\quad \intl_{|s|> \log{|y|}} \frac{d}{d\theta} g(s; y, \theta) e^{-\frac{t s^2}{2}}\, \frac{ds}{2 \pi} = O(e^{-\epsilon \log^2{|y|}}).
	\end{aligned}
\end{equation}

Now, split the integral in~\eqref{eq:expr_B} in two parts, over~$|s| \le \log{|y|}$ and over~$|s|>\log{|y|}$. Plug in~\eqref{eq2.4} into the first part, extend the leading term integral to the whole real line, which only introduces an exponentially small error, and evaluate it; then notice that the error term integrates to~$O\left(\frac{\log^2|y|}{|y|}\right)$, and the second part is exponentially small due to~\eqref{eq2.7}. Together with
\begin{equation}
	\frac{\GammaF{1-\frac{y}{t}}}{\sqrt{2 \pi t}} e^{\frac{y}{t} \log{\frac{|y|}{t}}} = \frac{\sqrt{|y|}}{t} e^{-\frac{|y|}{t}}\left(1 + O\left(\frac{1}{y}\right)\right),
\end{equation}
as~$y \to -\infty$, this yields the asymptotic formula for~$B(y; \theta)$ from~\eqref{lemma1:eqmm}. The same argument applies to the $\theta$-derivative of~$B(y; \theta)$.
\\[1ex]
\noindent \textbf{c)} The most interesting and delicate part is the asymptotic of~$A(x; \theta)$ as~$x \to -\infty$. Rewrite~$A(x; \theta)$ as 
\begin{equation}
	\label{eq2.10}
	A(x; \theta) = e^{\frac{1}{2t} (x+i \theta)^2 } \suml_{k=0}^{\infty} \frac{1}{k!} e^{- \frac{t}{2} \left(k + \frac{x+ i \theta}{t}\right)^2 },
\end{equation}
and replace the exponent in the sum via the (Gaussian characteristic function) identity
\begin{equation}
	e^{-\frac{tz^2}{2}} = \frac{1}{\sqrt{2 \pi t}} \intl_{-\infty}^{+\infty} e^{- \frac{s^2}{2t} + i s z} \, ds.
\end{equation}
Interchanging the sum and the integral by Fubini's theorem yields
\begin{equation}
	A(x; \theta) = \frac{1}{\sqrt{2 \pi t}} \intl_{-\infty}^{+\infty} \myexp{- \frac{\left(s-i(x+i \theta)\right)^2}{2t} + e^{is}}\, ds. 
\end{equation}
Changing variables in this integral, $s \mapsto \frac{\sqrt{t}s}{\sqrt{1 + |x|}} - i \log{\frac{|x|}{t}}$, and shifting the contour to the real line allows us to write~$A(x;\theta)$ as
\begin{equation}
	\label{eq2.13}
	A(x; \theta) = \frac{e^{\frac{1}{2t} (\phi(x)+i \theta)^2 +\frac{|x|}{t}}}{\sqrt{2\pi} \sqrt{1+|x|}} \intl_{-\infty}^{+\infty} h(s; x,\theta)\, ds,
\end{equation}
where
\begin{equation}
	h(s; x, \theta) = \myexp{-\frac{s^2}{2(1+|x|)} + \frac{is(\phi(x) + i \theta)}{\sqrt{t} \sqrt{1+|x|}} + \frac{|x|}{t} \left(e^{\frac{i \sqrt{t} s}{\sqrt{1+|x|}}} - 1\right)}.
\end{equation}

As~$x \to -\infty$, the integrand~$h(s; x, \theta)$ concentrates near~$s_k = \frac{2 \pi \sqrt{1 + |x|}}{\sqrt{t}} k$, $k \in \Z$. Assuming that~$|x|$ is large, we can form a pairwise disjoint union of intervals,
\begin{equation}
	L_x = \bigcup_{k \in \Z} \{ s|\, |s-s_k| \le \log{|x|} \}.
\end{equation}
Split the integral in~\eqref{eq2.13} as
\begin{equation}
	A(x; \theta) = \frac{e^{\frac{1}{2t} (\phi(x)+i \theta)^2 +\frac{|x|}{t}}}{\sqrt{2\pi} \sqrt{1+|x|}} \left( \suml_{k \in \Z}\intl_{|s|\le \log{|x|}} h(s+s_k; x,\theta)\, ds + \intl_{\R \setminus L_x} h(s; x,\theta)\, ds\right),
\end{equation}
and set
\begin{equation}
	\hat{h}_k^{\mathrm{S}}(s; x, \theta) = \frac{1}{2}\left(\hat{h}_k(s; x, \theta)+\hat{h}_k(-s; x, \theta)\right),
\end{equation}
where
\begin{equation}
	\hat{h}_k(s; x, \theta) = \myexp{\frac{s^2}{2}+ \frac{2 \pi^2 k^2 - 2\pi i (\phi(x) + i \theta) k}{t}} h(s+s_k; x, \theta).
\end{equation}
Then, introduce
\begin{equation}
	\label{eq:I_k}
	I_k(x, \theta) = \myexp{-\frac{2 \pi^2 k^2 - 2\pi i (\phi(x) + i \theta) k}{t}} \intl_{|s|\le \log{|x|}} e^{-\frac{s^2}{2}} \hat{h}_k^{\mathrm{S}}(s; x, \theta) \, ds,
\end{equation}
together with
\begin{equation}
	\begin{aligned}
		&I^{(1)}(x; \theta) = \frac{1}{\sqrt{2 \pi}} \suml_{|k| \le \log{|x|}} I_k(x, \theta), \\
		\label{eq:aympt_I2}
		&I^{(2)}(x; \theta) = \frac{1}{\sqrt{2 \pi}} \suml_{|k| > \log{|x|}} \intl_{|s| \le \log{|x|}} h(s+s_k; x, \theta)\, ds,\\ 
		& I^{(3)}(x, \theta) = \frac{1}{\sqrt{2\pi}} \intl_{\R \setminus L_x} h(s; x,\theta) \, ds.
	\end{aligned}
\end{equation}
With this notation in mind, $A(x;\theta)$ becomes
\begin{equation}
	\label{eq2.19}
	A(x; \theta) = \frac{e^{\frac{1}{2t} (\phi(x)+i \theta)^2 +\frac{|x|}{t}}}{\sqrt{1+|x|}} (I^{(1)}(x, \theta) + I^{(2)}(x, \theta) + I^{(3)}(x, \theta)).
\end{equation}

We turn our attention to the first term~$I^{(1)}(x, \theta)$. A straightforward series expansion of~$\hat{h}_k^{\mathrm{S}}$, as~$x \to -\infty$, gives us
\begin{equation}
	\label{eq2.21}
	\begin{aligned}
		\hat{h}_k^{\mathrm{S}}(s; x,\theta) =& 1 + \frac{1}{2t |x|} \left(\frac{t^2 s^4}{12} - s^2 \left(\frac{ts^2}{6} - \left(\log{\frac{|x|}{t}} +i(\theta + 2 \pi k)\right)\right)^2\right) + O\left(\frac{\log^{12}{|x|}}{x^2}\right),
	\end{aligned}
\end{equation}
where both the error term and its $\theta$-derivative are uniform in~$\theta \in [-\pi, \pi]$, in $|k| \le \log{|x|}$, in~$|s| \le \log{|x|}$, and in~$t>0$ on compacts. Inserting this expression in~\eqref{eq:I_k} produces
\begin{equation}
	\label{eq2.22}
	\begin{aligned}
		I^{(1)}(x,\theta) &= \suml_{|k| \le \log{|x|}} \myexp{-\frac{2 \pi^2 k^2 - 2\pi i (\phi(x) + i \theta) k}{t}} + O\left(\frac{\log^{2}{|x|}}{x}\right),\\
		&=\suml_{k \in \Z} \myexp{-\frac{2 \pi^2 k^2 - 2\pi i (\phi(x) + i \theta) k}{t}} + O\left(\frac{\log^{2}{|x|}}{x}\right).
	\end{aligned}
\end{equation}
Note that extending the integral to the whole real line can only contribute~$O(e^{-\epsilon \log^2{|x|}})$; in this way we obtain the first expression in~\eqref{eq2.22}. By the same token, extending the sum to all the integers can only add an error of order~$O(e^{-\epsilon \log^2{|x|}})$; this gives the second line in~\eqref{eq2.22}. Since all the estimates are uniform in~$\theta \in [-\pi, \pi]$, so is the final error term.

Next, we proceed with~$I^{(2)}(x, \theta)$. The bound 
\begin{equation}
	|h(s + s_k; x, \theta)| \le \myexp{- \frac{(s+s_k)^2}{2(1+|x|)} - \frac{(s+s_k) \theta}{\sqrt{t}\sqrt{1 + |x|}} +\frac{|x|}{t}\left(\cos{\frac{\sqrt{t}s}{\sqrt{1+|x|}}}-1\right)}
\end{equation}
is immediate.  For~$|s| \le \log{|x|}$, expanding the cosine term in a Taylor series, as~$x \to -\infty$, yields an expression that combines nicely with $-\frac{s^2}{2(1+|x|)}$ and produces~$- \frac{s^2}{2}$. After straightforward simplifications, we arrive at
\begin{equation}
	|h(s + s_k; x, \theta)| \le C e^{-2\epsilon(k^2 + s^2)},
\end{equation}
for some~$\epsilon>0$. Using this in~\eqref{eq:aympt_I2} gives an exponential bound for~$I^{(2)}(x, \theta)$,
\begin{equation}
	|I^{(2)}(x, \theta)| \le C \suml_{|k| > \log{|x|}} e^{-2\epsilon k^2} \le \tilde{C} e^{-\epsilon \log^2{|x|}}. 
\end{equation}

To deal with the last term, $I^{(3)}(x, \theta)$, observe that for~$s \notin L_x$ one has
\begin{equation}
	1- \cos{\frac{\sqrt{t}s}{\sqrt{1 + |x|}}}=1- \cos{\frac{\sqrt{t}(s-s_k)}{\sqrt{1 + |x|}}} \ge 2 \epsilon \frac{t \log^2{|x|}}{|x|},
\end{equation}
for some~$\epsilon>0$. We then find the estimate 
\begin{equation}
	|h(s; x, \theta)| \le \myexp{- \frac{s^2}{2(1+|x|)} + \frac{\pi |s|}{\sqrt{t}\sqrt{1 + |x|}} -2 \epsilon \log^2{|x|}}.
\end{equation}
Bounding~$I^{(3)}(x, \theta)$, we get
\begin{equation}
	|I^{(3)}(x, \theta)|= \frac{1}{\sqrt{2\pi}}\left|\intl_{\R \setminus L_x} h(s; x, \theta) \, ds \right| \le \frac{e^{- 2\epsilon \log^2{|x|}}}{\sqrt{2\pi}} \intl_{-\infty}^{+\infty} e^{-\frac{s^2}{2(1+|x|)} + \frac{\pi |s|}{\sqrt{t} \sqrt{1 + |x|}}}\, ds \le C e^{-\epsilon \log^2{|x|}}, 
\end{equation}
for some~$C>0$ uniform in~$t>0$ on compacts, as long as~$|x|$ is large enough.

To conclude, notice that, uniformly in~$\theta \in [-\pi, \pi]$, one also has 
\begin{equation}
	\frac{d}{d\theta} I^{(j)}(x,\theta) = O(e^{-\epsilon \log^2{|x|}}),\quad j=2,3,
\end{equation}
which follows simply by taking the $\theta$-derivative under the integral and applying similar estimates. Further, differentiating~\eqref{eq2.21} shows that the power of~$\log{|x|}$ drops by one. This transfers into the final asymptotics for~$\frac{d}{d\theta} I^{(1)}(x; \theta)$. The last piece of argument is to use
\begin{equation}
	\frac{1}{\sqrt{1+|x|}} = \frac{1}{\sqrt{|x|}} \left(1 + O\left(\frac{1}{|x|}\right)\right),
\end{equation}
as~$x \to -\infty$, and to collect all the integrals in~\eqref{eq2.19}. This finishes the proof.

\subsection{Proof of Claim (3) in Theorem~\ref{thm1}}
\label{sec:proof_thm1}
Our first goal is to prove~\eqref{eq:th1_var}. Proposition~\ref{prop1.1} yields
\begin{equation}
	I(a) \df \var{\#_{[a,+\infty)}(\crit)} = \intl_{a}^{+\infty} \intl_{-\infty}^a K(x,y) K(y,x)\, dx dy.
\end{equation}
We fix~$r>0$ large enough, assume that~$a < -r$, and split the integral as
\begin{equation}
	\label{eq:thm1_eq_I}
	I(a) = \intl_{-r}^{+\infty} \intl_{-\infty}^a K(x,y) K(y,x)\, dx dy + \intl_{a}^{-r} \intl_{-\infty}^a K(x,y) K(y,x)\, dx dy.
\end{equation}
Lemma~\ref{lemma2} shows that the first term is small,
\begin{equation}
	\left|\intl_{-r}^{+\infty} \intl_{-\infty}^a K(x,y) K(y,x)\, dx dy \right| \le C \intl_{-r}^{+\infty} \intl_{-\infty}^{a} \frac{(1+x^2) e^{-x}}{(1+x-y)^2}\, dx dy = C \intl_{-r}^{+\infty} \frac{(1+x^2) e^{-x}}{1+x-a}\, dx = O\left(\frac{1}{|a|}\right),
\end{equation}
as~$a \to -\infty$.

Consequently, we need only focus on the second term in~\eqref{eq:thm1_eq_I}. Set 
\begin{equation}
	S(x,y) = \suml_{\lambda \in \Lambda_t} e^{-\frac{t \lambda^2}{2} + i \lambda \phi(x)} \frac{\sin{\left(\frac{\pi}{t} (\phi(x) - \phi(y)) + i \pi \lambda \right)}}{\frac{\pi}{t} (\phi(x) - \phi(y)) + i \pi \lambda},
\end{equation}
and notice that clearly
\begin{equation}
	\label{eq2.55}
	|S(x,y)| \le \frac{C}{1+|x-y|}.
\end{equation}
When we plug in the asymptotics~\eqref{eq:lemma1.11_asympt} from Lemma~\ref{lemma3} into the second term, the error becomes
\begin{equation}
	R(a) \df \frac{1}{t^2} \intl_{a}^{-r} \intl_{-\infty}^a \left(S(y,x) R^{--}(x,y) + S(x,y) R^{--}(y,x) + R^{--}(x,y)R^{--}(y,x)\right) \, dx dy,
\end{equation}
and we have
\begin{equation}
	|R(a)| \le C \intl_{a}^{-r} \intl_{-\infty}^a \frac{\frac{\log^2{|x|}}{|x|} + \frac{\log^2{|y|}}{|y|}}{(1+x-y)^2} \, dx dy.
\end{equation}

Since we may choose~$r>0$ arbitrarily large, we have
\begin{equation}
	|R(a)| \le 2 C \intl_{a}^{-r} \intl_{-\infty}^a \frac{\frac{\log^2{|x|}}{|x|}}{(1+x-y)^2} \, dx dy = 2C \intl_{r}^{|a|} \frac{\log^2{x}}{x(1+|a|-x)}\, dx.
\end{equation}
By splitting the last integral at~$x=|a|/2$, we finally find
\begin{equation}
	R(a) = O\left(\frac{\log^3{|a|}}{|a|}\right), \quad a \to -\infty.
\end{equation}
Altogether, this yields
\begin{equation}
	\label{eq2.59}
	I(a) = \frac{1}{t^2} \intl_{a}^{-r} \intl_{-\infty}^a S(x,y) S(y,x) \, dx dy + O\left(\frac{\log^3{|a|}}{|a|}\right).
\end{equation}

To handle the integral above, define
\begin{equation}
	G(x,y) \df \suml_{\lambda_1, \lambda_2 \in \Lambda_t} e^{-\frac{ t(\lambda_1^2 + \lambda_2^2)}{2} + i(\lambda_1 x - \lambda_2 y)} \frac{\sin{(\frac{\pi}{t} (x-y) + i\pi\lambda_1)}}{\frac{\pi}{t} (x-y) + i \pi \lambda_1} \frac{\sin{(\frac{\pi}{t} (x-y) + i\pi\lambda_2)}}{\frac{\pi}{t} (x-y) + i \pi \lambda_2}, 
\end{equation}
and change variables~$x \mapsto \phi^{-1}(x)$ and~$y \mapsto \phi^{-1}(y)$ in~\eqref{eq2.59}; Remark~\ref{rem1.7} justifies the change. Keeping only the leading term from~\eqref{eq:dxphiinv}, in view of~\eqref{eq2.55}, will only introduce an error negligible compared to~$O\left(\frac{\log^3{|a|}}{|a|}\right)$, so we get
\begin{equation}
	I(a) = \frac{1}{t^2} \intl_{\phi(a)}^{\phi(-r)} \intl_{-\infty}^{\phi(a)} G(x,y) \, dx dy + O\left(\frac{\log^3{|a|}}{|a|}\right).
\end{equation}
Again because of~\eqref{eq2.55}, shifting the upper limit in the $x$-integral by a finite amount can only introduce an error of order~$O\left(\frac{1}{|a|}\right)$. Thus,
\begin{equation}
	\label{eq:lead_int_err}
	I(a) = \frac{1}{t^2} \intl_{\phi(a)}^{0} \intl_{-\infty}^{\phi(a)} G(x,y) \, dx dy + O\left(\frac{\log^3{|a|}}{|a|}\right).
\end{equation}
By introducing new coordinates, $u = x-y$ and~$v= y$, we rewrite the leading term as
\begin{equation}
	\label{eq:lead_int_err_1st}
	I^{L}(a) \df \frac{1}{t^2} \intl_{0}^{+\infty}du \intl_{\phi(a)-u}^{(-u)\wedge \phi(a)} \!\!\!dv  \suml_{\lambda_1,\lambda_2 \in \Lambda_t} e^{-\frac{t(\lambda_1^2 + \lambda_2^2)}{2} + i(\lambda_1 - \lambda_2) v + i\lambda_1 u } \frac{\sin{(\frac{\pi u}{t} + i \pi \lambda_1)}}{\frac{\pi u}{t} + i \pi \lambda_1} \frac{\sin{(\frac{\pi u}{t}  + i \pi \lambda_2)}}{\frac{\pi u}{t} + i\pi \lambda_2}.
\end{equation}
Split the above integral into~$I_1(a)$ and~$I_2(a)$, according to the diagonal and off-diagonal terms in the sum,
\begin{equation}
	\label{eq:lead_int}
	I^{L}(a) =\frac{1}{t^2} (I_1(a) + I_2(a)).
\end{equation}
\\[1ex]
\noindent \textbf{a)} First, let us deal with~$I_1(a)$. Define 
\begin{equation}
	\label{eq2.65}
	\tilde{F}(u) \df \suml_{\lambda \in \Lambda_t} e^{-t \lambda^2 + i\lambda u } \left(\frac{\sin{(\frac{\pi u}{t} + i \pi \lambda)}}{\frac{\pi u}{t} + i \pi \lambda}\right)^2.
\end{equation}
Then,
\begin{equation}
	\label{eq:int_I1_diag}
	\begin{aligned}
		I_1(a) &\df \intl_{0}^{+\infty}du \intl_{\phi(a)-u}^{(-u)\wedge \phi(a)} \!\!\!dv\, \tilde{F}(u) = \intl_{0}^{+\infty}(u \wedge (-\phi(a))) \tilde{F}(u)\, du\\
		&= \intl_{0}^{-\phi(a)} u \tilde{F}(u)\, du - \phi(a) \intl_{-\phi(a)}^{+\infty} \tilde{F}(u)\, du.
	\end{aligned}
\end{equation}
Note that
\begin{equation}
	\left| \frac{1}{(u+i t \lambda)^2} - \frac{1}{u^2} \right| \le \frac{5 t |\lambda|}{2 |u|^3},
\end{equation}
which implies 
\begin{equation}
	\label{eq2.87}
	\tilde{F}(u) = \frac{t^2 F(u)}{\pi^2 u^2} + O\left(\frac{1}{u^3}\right),
\end{equation}
as~$u \to +\infty$, where
\begin{equation}
	\label{eq2.86}
	F(u) \df \suml_{\lambda \in \Lambda_t} e^{-t \lambda^2 + i \lambda u } \sin^2\!\!\left(\frac{\pi u}{t} + i \pi \lambda\right).
\end{equation}
By using the Euler formulas and shifting the summation index, it follows that
\begin{equation}
	\label{eq2.70}
	F(u) = -\suml_{\lambda \in\Lambda_t \setminus \{0\}} e^{-t \lambda^2 + i \lambda u} \sinh^2{\pi \lambda}.
\end{equation}
Observe that the term $\lambda=0$ vanishes in this Fourier expansion, and~$F$ turns out to be~$t$-periodic with
\begin{equation}
	\intl_{0}^t F(u) \, du =0.
\end{equation}
Consequently, the primitive
\begin{equation}
	\hat{F}(u) = \intl_{0}^u F(s) \, ds
\end{equation}
is a well-defined continuous \textit{bounded} periodic function. We note that the vanishing of the~$\lambda=0$ term, the \textit{zero mode}, is exactly what will result in a bounded variance. As we will see, the contribution of $I_2(a)$ is automatically bounded, and thus does not affect this conclusion.

Let us simplify~\eqref{eq:int_I1_diag} by absorbing as much as possible of $a$-dependence in the error term. First, we show that~$u \tilde{F}(u)$ is integrable over~$[0,+\infty)$. Take some~$\delta>0$ and use~\eqref{eq2.87} to write
\begin{equation}
	\label{eq:convFu}
	\intl_{\delta}^{+\infty} u \tilde{F}(u)\, du =\frac{t^2}{\pi^2} \intl_{\delta}^{+\infty} \left(\frac{F(u)}{u} + O\left(\frac{1}{u^2}\right)\right)\, du.
\end{equation}
The error term is clearly integrable, and the boundedness of the primitive~$\hat{F}$ causes the leading term to be integrable as well, by Dirichlet's test. The absence of the zero mode is exactly what caused the \textit{cancellations}, causing the integral to converge \textit{conditionally}. Now, we can rewrite~\eqref{eq:int_I1_diag} as
\begin{equation}
	I_1(a) = \intl_{0}^{+\infty} u \tilde{F}(u)\, du - \intl_{-\phi(a)}^{+\infty} (u + \phi(a)) \tilde{F}(u)\, du = \intl_{0}^{+\infty} u \tilde{F}(u)\, du - \intl_{0}^{+\infty} u \tilde{F}(u-\phi(a))\, du.
\end{equation}
The second term turns out to be asymptotically small. Indeed, since~$-\phi(a) \to +\infty$ as~$a \to -\infty$, we can rely on the same expansion~\eqref{eq2.87}, so we get
\begin{equation}
	\intl_{0}^{+\infty} u \tilde{F}(u-\phi(a))\, du =  \frac{t^2}{\pi^2} \intl_{0}^{+\infty} \frac{u F(u - \phi(a))}{(u- \phi(a))^2} \,du + O\left(\frac{1}{|a|}\right).
\end{equation}
Integrating by parts, we arrive at
\begin{equation}
	\intl_{0}^{+\infty} u \tilde{F}(u-\phi(a))\, du =  \frac{t^2}{\pi^2} \intl_{0}^{+\infty} \frac{u+\phi(a)}{(u- \phi(a))^3} \hat{F}(u - \phi(a)) \,du + O\left(\frac{1}{|a|}\right) = O\left(\frac{1}{|a|}\right).
\end{equation}
Collecting the terms yields an asymptotic expansion for~$I_1(a)$, where the leading term is constant.
\begin{equation}
	I_1(a) = \intl_{0}^{+\infty} u \tilde{F}(u)\, du +  O\left(\frac{1}{|a|}\right).
\end{equation}
At this juncture, let us reiterate that were it not for the vanishing of the~$\lambda=0$ term in~\eqref{eq2.70}, which resulted in~$\hat{F}(u)$ being bounded and $u \tilde{F}(u)$ being integrable, we would never have had~$I_1(a) = O(1)$.

While the integral above is convergent, it is only \textit{conditionally} convergent. Therefore, it is desirable to upgrade the convergence to the absolute one. A simple identity
\begin{equation}
	\left(\frac{\sin{z}}{z}\right)^2 = \intl_{-\infty}^{+\infty} [1 - |s|]^+ e^{2 i s z}\, ds,
\end{equation}
where~$[\cdot]^+ = \cdot \vee 0$, allows us to rewrite~\eqref{eq2.65} as
\begin{equation}
	\tilde{F}(u) = \suml_{\lambda \in \Lambda_t} e^{-t \lambda^2 + i \lambda u } \intl_{-\infty}^{+\infty} \left[1 - |s|\right]^+ e^{2 \pi i s  (\frac{u}{t} + i\lambda)}\, ds.
\end{equation}
Let us recall~\eqref{eq:rho}, and notice that~$\rho$ is even and~$\rho(0)=1$. By shifting the variable in the integral and applying Fubini's theorem, one readily obtains
\begin{equation}
	\label{eq:eq2.81}
	\begin{aligned}
		\tilde{F}(u) &= \suml_{\lambda \in \Lambda_t} \intl_{-\infty}^{+\infty} e^{-2 \pi s (\lambda - \frac{i u}{t})} \left[1 - \left|s-\frac{t}{2\pi} \lambda\right|\right]^+ \, ds = \intl_{-\infty}^{+\infty} \rho(s) e^{\frac{2\pi i u s}{t}}\, ds = 2 \intl_{0}^{+\infty} \rho(s) \cos{\frac{2\pi u s}{t}}\, ds.
	\end{aligned}
\end{equation}
Note that the use of Fubini's theorem is justified due to the following easy bound. For a fixed~$s \in \R$, the summation is effectively over~$\lambda \in \Lambda_t$ such that~$|s-\frac{t}{2\pi} \lambda| \le 1$. Thus, using~$-\frac{t}{\pi} \lambda s = (\frac{t}{2\pi} \lambda-s)^2 - \frac{t^2}{4\pi^2}\lambda^2 - s^2$, we find that
\begin{equation}
	\label{eq2.82}
	e^{-2 \pi \lambda s} \left[1-\left|s-\frac{t}{2\pi}\lambda\right|\right]^+ \le C e^{- \epsilon (\lambda^2 +s^2)},
\end{equation}
for some~$\epsilon>0$, and interchanging the integral and the sum is justified. Additionally, this bound means that~$\rho(s)$ decays fast as~$|s| \to \infty$, unlike~$\tilde{F}(u)$ itself,
\begin{equation}
	\label{eq:bound_rho}
	|\rho(s)| \le C e^{-\epsilon s^2}.
\end{equation}

Next, let us prove that
\begin{equation}
	\label{eq:rhoL1}
	\frac{\rho'(s)}{s} \in L_1(\R).
\end{equation}
Clearly, $\rho$ is smooth on~$\R \setminus \Z$ up to the boundary and~$\rho'$ satisfies the same type of bound~\eqref{eq:bound_rho} as~$\rho$. In particular, $\frac{\rho'(s)}{s}$ decays exponentially fast at infinity. We only need to check behavior of~$\rho'$ near zero. We can take one-sided derivatives in~$s$ under the sum in~\eqref{eq:rho}, and it turns out that~$\rho$ is twice differentiable at~$s=0$, and~$\rho'(0)=0$, as well as~ $|\rho''(0)|<\infty$. Indeed, for~$s \in [0,1]$ one can write
\begin{equation}
	\rho(s) = 1+ \left(e^{-\frac{4 \pi^2 s}{t}} -1\right)s.
\end{equation}
Evaluating one-sided derivatives and using the even symmetry, we find that~$\rho'(+0)=\rho'(-0) = \rho'(0) = 0$ and that~$|\rho''(+0)|=|\rho''(-0)|=|\rho''(0)|<\infty$. In particular, there is no singularity of~$\frac{\rho'(s)}{s}$ at~$s=0$ and~\eqref{eq:rhoL1} checks out.

Now, integrating by parts, we observe that~\eqref{eq:eq2.81} implies
\begin{equation}
	u \tilde{F}(u) = - \frac{t}{\pi} \intl_{0}^{+\infty} \rho'(s) \sin{\frac{2 \pi u s}{t}}\, ds.
\end{equation}
Taking an integral in~$u$ and applying Riemann--Lebesgue's lemma show that
\begin{equation}
	\intl_0^r u \tilde{F}(u)\, du = -\frac{t^2}{2 \pi^2} \intl_{0}^{+\infty} \rho'(s) \frac{1 - \cos{\frac{2 \pi r s}{t}}}{s}\, ds \underset{r \to + \infty}{\longrightarrow} -\frac{t^2}{2 \pi^2} \intl_0^{+\infty} \frac{\rho'(s)}{s}\, ds.
\end{equation}
Note that this supplies an alternative proof of the convergence of the integral on the left-hand side for $r = +\infty$. Integrating by parts again in the latter expression, we find
\begin{equation}
	\intl_0^{+\infty} u \tilde{F}(u)\, du = \frac{t^2}{2 \pi^2} \intl_0^{+\infty} \frac{1-\rho(s)}{s^2}\, ds.
\end{equation}
Finally, we arrive at the formula
\begin{equation}
	\label{eq:lead_int1}
	I_1(a) = \frac{t^2}{2 \pi^2} \intl_0^{+\infty} \frac{1-\rho(s)}{s^2}\, ds + O\left(\frac{1}{|a|}\right).
\end{equation}
\\[1ex]
\noindent \textbf{b)} We are going to handle the off-diagonal term~$I_2(a)$ in~\eqref{eq:lead_int}. Write
\begin{equation}
	I_2(a) \df \intl_{0}^{+\infty}du \intl_{\phi(a)-u}^{(-u)\wedge \phi(a)} \!\!\!dv \suml_{\substack{\lambda_1, \lambda_2 \in \Lambda_t \\ \lambda_1 \ne \lambda_2}} e^{-\frac{ t(\lambda_1^2 + \lambda_2^2)}{2} +i\lambda_1 u + i(\lambda_1 - \lambda_2)v} \frac{\sin{(\frac{\pi}{t} u + i\pi\lambda_1)}}{\frac{\pi}{t} u + i \pi \lambda_1} \frac{\sin{(\frac{\pi}{t} u + i\pi\lambda_2)}}{\frac{\pi}{t} u + i \pi \lambda_2}. 
\end{equation}
Integrating in~$v$ yields
\begin{equation}
	\begin{aligned}
		I_2(a) = \intl_{0}^{+\infty} \Bigg[\suml_{\substack{\lambda_1,\lambda_2 \in \Lambda_t \\ \lambda_1\ne \lambda_2}} &e^{-\frac{ t(\lambda_1^2 + \lambda_2^2)}{2}+ i \lambda_2 u+i(\lambda_1 - \lambda_2) \phi(a) } \frac{e^{i(\lambda_1 - \lambda_2)\, u \wedge (-\phi(a))}-1}{i(\lambda_1 - \lambda_2)} \\
		&\times \frac{\sin{(\frac{\pi}{t} u + i\pi\lambda_1)}}{\frac{\pi}{t} u + i \pi \lambda_1} \frac{\sin{(\frac{\pi}{t} u + i\pi\lambda_2)}}{\frac{\pi}{t} u + i \pi \lambda_2} \Bigg]\, du.
	\end{aligned}
\end{equation}
Note that the following simple inequality holds for the expression in the square brackets,
\begin{equation}
	\label{eq:off_diag_bound1}
	\left|\Bigg[\ldots \Bigg] \right| \le \frac{C}{(1+|u|)^2},
\end{equation}
where~$C>0$ is an absolute constant. Moreover, the same inequality holds if~$u\wedge (-\phi(a))$ is replaced with~$u$ or~$-\phi(a)$. In all three cases, integrating the expression in the square brackets over~$[-\phi(a), + \infty)$ yields
\begin{equation}
	\intl_{-\phi(a)}^{+\infty} \Bigg[\ldots \Bigg] = O\left(\frac{1}{|a|}\right).
\end{equation}
This means that we can replace~$u\wedge (-\phi(a))$ with~$u$ and extend the integral to the full half-line, introducing an error of order at most~$O(1/|a|)$,
\begin{equation}
	\label{eq2.113}
	\begin{aligned}
		I_2(a) = \intl_{0}^{+\infty} \suml_{\substack{\lambda_1,\lambda_2 \in \Lambda_t \\ \lambda_1\ne \lambda_2}} &e^{-\frac{ t(\lambda_1^2 + \lambda_2^2)}{2} } e^{i(\lambda_1 - \lambda_2) \phi(a) }\frac{e^{i \lambda_1 u} - e^{i \lambda_2 u}}{i(\lambda_1 - \lambda_2)} \\
		&\times \frac{\sin{(\frac{\pi}{t} u + i\pi\lambda_1)}}{\frac{\pi}{t} u + i \pi \lambda_1} \frac{\sin{(\frac{\pi}{t} u + i\pi\lambda_2)}}{\frac{\pi}{t} u + i \pi \lambda_2} \, du + O\left(\frac{1}{|a|}\right).
	\end{aligned}
\end{equation}

We shall use the following identity, 
\begin{equation}
	\label{eq2.114}
	\frac{\sin{(z + a)}}{z+a} \frac{\sin{(z + b)}}{z+b} =  \intl_{-\infty}^{+\infty} e^{2 i s (z + \frac{a+b}{2})} \frac{\sin{\left((a-b)[1-|s|]^+\right)}}{a-b}\, ds,
\end{equation}
which is easy to check directly, to rewrite~\eqref{eq2.113} as
\begin{equation}
	\begin{aligned}
		I_2(a) = \intl_{0}^{+\infty} \suml_{\substack{\lambda_1,\lambda_2 \in \Lambda_t \\ \lambda_1\ne \lambda_2}} e^{-\frac{ t(\lambda_1^2 + \lambda_2^2)}{2} } e^{i(\lambda_1 - \lambda_2) \phi(a) } \intl_{-\infty}^{+\infty} &\frac{e^{\frac{2 \pi i u s}{t}}( e^{i \lambda_1 u} - e^{i \lambda_2 u})}{i(\lambda_1 - \lambda_2)} e^{-\pi (\lambda_1 + \lambda_2)s}\\
		&\times \frac{\sinh{( \pi (\lambda_1 - \lambda_2) [1 - |s|]^+)}}{\pi (\lambda_1 - \lambda_2)} \, ds\, du + O\left(\frac{1}{|a|}\right).
	\end{aligned}
\end{equation}
Splitting the (inner) $s$-integral in two parts according to~$e^{i u \lambda_1} - e^{i u \lambda_2}$, changing variables~$s \mapsto s-\frac{t}{2\pi}\lambda_1$ and~$s \mapsto s-\frac{t}{2\pi}\lambda_2$, and applying Fubini's theorem, one gets
\begin{equation}
	\label{eq2.116}
	\begin{aligned}
		I_2(a) =& \intl_{0}^{+\infty}du \intl_{-\infty}^{+\infty} ds \suml_{\substack{\lambda_1,\lambda_2 \in \Lambda_t \\ \lambda_1\ne \lambda_2}}\Bigg[ \frac{e^{i(\lambda_1-\lambda_2) \phi(a) + \frac{t}{2}\lambda_1 \lambda_2}}{i \pi (\lambda_1 - \lambda_2)^2}\Bigg( e^{-\frac{t}{2}\lambda_2^2} \sinh{\left(\pi(\lambda_1-\lambda_2) \left[1 - \left|s-\frac{t}{2\pi} \lambda_1\right|\right]^+\right)} \\
		&-  e^{-\frac{t}{2} \lambda_1^2} \sinh{\left(\pi(\lambda_1 - \lambda_2) \left[1 - \left|s-\frac{t}{2\pi} \lambda_2\right|\right]^+\right)}\Bigg) e^{-\pi (\lambda_1 + \lambda_2)s} e^{\frac{2 \pi i u s}{t}} \Bigg] + O\left(\frac{1}{|a|}\right)\\
		=&\frac{t}{2\pi i}\intl_{0}^{+\infty}du \intl_{-\infty}^{+\infty} \rho_{\phi(a)}(s) e^{\frac{2 \pi i u s}{t}}\, ds + O\left(\frac{1}{|a|}\right) \\
		=& \frac{t}{2\pi}\intl_{0}^{+\infty}du \intl_{-\infty}^{+\infty} \rho_{\phi(a)}(s) \sin{\left(\frac{2 \pi u s}{t}\right)}\, ds + O\left(\frac{1}{|a|}\right),
	\end{aligned}
\end{equation}
where~$\rho_a$ is given by~\eqref{eq:rhoa}. We note that to obtain the second identity in~\eqref{eq2.116}, one can simply change~$(\lambda_1, \lambda_2) \mapsto (\lambda_2,\lambda_1)$ in the sum; and to obtain the last, one simply uses~$\rho_a(-s) = - \rho_a(s)$, which follows from~\eqref{eq:rhoa} by changing~$(\lambda_1, \lambda_2,s) \mapsto (-\lambda_1, -\lambda_2, -s)$. To justify the use of Fubini's theorem, we note that, similarly to Part \textbf{a)}, the expression under the hyperbolic sine is supported only on~$|s-\frac{t}{2\pi}\lambda| < 1$. The same elementary identity as earlier, $-\frac{t}{\pi} \lambda s = (\frac{t}{2\pi} \lambda-s)^2 - \frac{t^2}{4\pi^2}\lambda^2 - s^2$, shows that the expression in the square brackets in~\eqref{eq2.116} admits a majorant,
\begin{equation}
	\label{eq2.117}
	\left|\Bigg[\ldots \Bigg]\right| \le C e^{-\epsilon (\lambda_1^2 + \lambda_2^2 + s^2)}.
\end{equation}
This concludes the argument, and additionally establishes the Gaussian-like decay for~$\rho_a(s)$ as~$|s| \to \infty$. Note that, unlike in Part~\textbf{a)}, the double sum reduces to a (rapidly convergent) \textit{infinite} single sum. 

Our next goal is to establish that
\begin{equation}
	\frac{\rho_a(s)}{s} \in L_1(\R).
\end{equation}
This follows immediately when one observes that~$\rho_a$ is smooth on~$\R \setminus \Z$ up to the boundary, and thus, by odd symmetry, $\rho_a$ is differentiable at~$s=0$, with~$\rho_a(0)=0$ and~$|\rho_a'(0)|< \infty$. Now, we are in a good place to use Riemann--Lebesgue's lemma once again to obtain
\begin{equation}
	\frac{t}{2\pi} \intl_{0}^{r} du \intl_{-\infty}^{+\infty} \rho_{a}(s) \sin{\frac{2 \pi u s}{t}}\, ds = \frac{t^2}{2\pi^2}\intl_{0}^{+\infty} \frac{\rho_a(s)}{s} \left(1-\cos{\frac{2 \pi r s}{t}}\right) \, ds \underset{r \to + \infty}{\longrightarrow}\frac{t^2}{2\pi^2} \intl_{0}^{+\infty} \frac{\rho_a(s)}{s}\, ds.
\end{equation}
Note that this also gives an alternative proof that the left-hand side integral is convergent for~$r=+\infty$. Finally, we can state that
\begin{equation}
	\label{eq:lead_int2}
	I_2(a) =\frac{t^2}{2\pi^2} \intl_{0}^{+\infty} \frac{\rho_{\phi(a)}(s)}{s}\, ds + O\left(\frac{1}{|a|}\right).
\end{equation}
Collecting the terms for~\eqref{eq:lead_int} from~\eqref{eq:lead_int1} and~\eqref{eq:lead_int2}, and carrying over the error from~\eqref{eq:lead_int_err}, we arrive at the final asymptotic identity~\eqref{eq:th1_var}.
\\[1ex]
\noindent \textbf{c)} The last missing piece is the asymptotic identity for the mean~\eqref{eq:th1_mean}. The proof of this is similar to the case of the variance and is considerably simpler. Since we already developed all the machinery necessary, below we will only present the main steps, and leave all the remaining details to the reader.

Choose~$r>0$ large enough, so that~$a<-r$, and write
\begin{equation}
	\mexp{\#_{[a,+\infty)}(\crit)} = \intl_{a}^{+\infty} K(x,x)\, dx = \intl_{a}^{-r} K(x,x)\, dx + \intl_{-r}^{+\infty} K(x,x)\, dx.
\end{equation}
By Lemma~\ref{lemma2}, the second integral only contributes~$O(1)$ as~$a \to -\infty$. Plugging in the asymptotics from Lemma~\ref{lemma3} into the first integral yields
\begin{equation}
	\intl_{a}^{-r} K(x,x)\, dx = \frac{1}{t} \intl_{a}^{-r} \suml_{\lambda \in \Lambda_t} e^{-\frac{t \lambda^2}{2} + i \lambda \phi(x)} \frac{\sin{i \pi \lambda}}{i \pi \lambda}\, dx + O(\log^3{|a|}). 
\end{equation}
Changing the variables~$x \mapsto \phi^{-1}(x)$ and neglecting the sub-leading terms gives us
\begin{equation}
	\intl_{a}^{-r} K(x,x)\, dx = \frac{1}{t}\intl_{\phi(a)}^{\phi(-r)} \suml_{\lambda \in \Lambda_t} e^{-\frac{t \lambda^2}{2} + i \lambda x} \frac{\sin{i \pi \lambda}}{i \pi \lambda}\, dx + O(\log^3{|a|}). 
\end{equation}
Pulling the sum out by Fubini's theorem, singling out the $\lambda=0$ term, and integrating term-wise, we see that everything is absorbed into~$O(\log^3{|a|})$, except for the $\lambda=0$ term. This leads to~\eqref{eq:th1_mean} and completes the proof of Theorem~\ref{thm1}.

\subsection{Proof of Claim (3) in Theorem~\ref{thm1_bulk}}
\label{proof:bulk_claim3}
The formula~\eqref{eq:th1bulk_mean} follows immediately in the same way as in the proof of Theorem~\ref{thm1}. The only nontrivial part is the variance asymptotics~\eqref{eq:th1bulk_var}, which essentially follows the same line of reasoning as in Section~\ref{sec:proof_thm1} with small adjustments. 

By Proposition~\ref{prop1.15}, one has
\begin{equation}
	\var{\#_{[a,\gamma]}(\critb)} = \intl_{a}^{\gamma}\left( \intl_{-\infty}^{a} + \intl_{\gamma}^{+\infty} \right)  \hat{K}(x,y) \hat{K}(y,x) \, dx dy.
\end{equation}
The bound~\eqref{eq:crit_bound} shows that
\begin{equation}
	\var{\#_{[a,\gamma]}(\critb)} = \intl_{a}^{0} \intl_{-\infty}^{a} \hat{K}(x,y) \hat{K}(y,x) \, dx dy + \intl_{a}^{\gamma} \intl_{\gamma}^{+\infty} \hat{K}(x,y) \hat{K}(y,x) \, dx dy + O\left(\frac{1}{|a|}\right). 
\end{equation}
The first integral is precisely the leading contribution analyzed in~\eqref{eq:lead_int_err}. So, one finds
\begin{equation}
	\label{eq:bulk_proof_eq1}
	\intl_{a}^{0} \intl_{-\infty}^{a} \hat{K}(x,y) \hat{K}(y,x) \, dx dy = I^{L}(\phi^{-1}(a)) = \frac{1}{2\pi^2} \intl_0^{+\infty} \left(\frac{1-\rho(s)}{s^2} + \frac{\rho_{a}(s)}{s}\right)\, ds + O\Bigg(\frac{1}{|a|}\Bigg),
\end{equation}
as~$a \to -\infty$, where~$I^L$ is defined in~\eqref{eq:lead_int_err_1st}.

Plug in~$\hat{K}(x,y)$ from~\eqref{eq:kern_bulk} into the second integral, which we denote by~$\frac{1}{t^2} \hat{I}(a)$. We then make the change of variables~$u = y-x$ and~$v = y$,
\begin{equation}
	\begin{aligned}
		\hat{I}(a) &= \intl_{a}^{\gamma} \intl_{\gamma}^{+\infty} \suml_{\lambda_1, \lambda_2 \in \Lambda_t} e^{-\frac{ t(\lambda_1^2 + \lambda_2^2)}{2} + i(\lambda_1 x - \lambda_2 y)} \frac{\sin{(\frac{\pi}{t} (x-y) + i\pi\lambda_1)}}{\frac{\pi}{t} (x-y) + i \pi \lambda_1} \frac{\sin{(\frac{\pi}{t} (x-y) + i\pi\lambda_2)}}{\frac{\pi}{t} (x-y) + i \pi \lambda_2}\, dx dy\\
		&=\intl_{0}^{+\infty}du \intl_{\gamma \vee (a+u)}^{\gamma+u} \!\!\!dv  \suml_{\lambda_1,\lambda_2 \in \Lambda_t} e^{-\frac{t(\lambda_1^2 + \lambda_2^2)}{2} - i(\lambda_1 - \lambda_2) v + i\lambda_1 u } \frac{\sin{(\frac{\pi u}{t} + i \pi \lambda_1)}}{\frac{\pi u}{t} + i \pi \lambda_1} \frac{\sin{(\frac{\pi u}{t}  + i \pi \lambda_2)}}{\frac{\pi u}{t} + i\pi \lambda_2}.
	\end{aligned}
\end{equation}
Splitting the sum into diagonal and off-diagonal terms, $\hat{I}_1(a)$ and~$\hat{I}_2(a)$, we see that
\begin{equation}
	\hat{I}_1(a) = \intl_{0}^{+\infty}  u \wedge (\gamma-a)  \suml_{\lambda \in \Lambda_t} e^{-t \lambda^2 + i\lambda u } \left(\frac{\sin{(\frac{\pi u}{t} + i \pi \lambda)}}{\frac{\pi u}{t} + i \pi \lambda}\right)^2 \, du, 
\end{equation}
in which we recognize~$I_1(\phi^{-1}(a-\gamma))$ from~\eqref{eq:int_I1_diag}. Hence,
\begin{equation}
	\label{eq:bulk_proof_eq2}
	\hat{I}_1(a) = \frac{t^2}{2 \pi^2} \intl_0^{+\infty} \frac{1-\rho(s)}{s^2}\, ds + O\left(\frac{1}{|a|}\right).
\end{equation}

For~$\hat{I}_2(a)$, we can integrate in~$v$, which yields
\begin{equation}
	\begin{aligned}
		\hat{I}_2(a) = \intl_{0}^{+\infty} \Bigg[\suml_{\substack{\lambda_1,\lambda_2 \in \Lambda_t \\ \lambda_1\ne \lambda_2}} &e^{-\frac{ t(\lambda_1^2 + \lambda_2^2)}{2}+ i \lambda_2 u-i\gamma(\lambda_1 - \lambda_2) } \frac{e^{i(\lambda_1 - \lambda_2)\, u \wedge (\gamma-a)}-1}{i(\lambda_1 - \lambda_2)} \\
		&\times \frac{\sin{(\frac{\pi}{t} u + i\pi\lambda_1)}}{\frac{\pi}{t} u + i \pi \lambda_1} \frac{\sin{(\frac{\pi}{t} u + i\pi\lambda_2)}}{\frac{\pi}{t} u + i \pi \lambda_2} \Bigg]\, du.
	\end{aligned}
\end{equation}
Repeating the argument around~\eqref{eq:off_diag_bound1} -- \eqref{eq2.113}, we find
\begin{equation}
	\begin{aligned}
		\hat{I}_2(a) = \intl_{0}^{+\infty} \suml_{\substack{\lambda_1,\lambda_2 \in \Lambda_t \\ \lambda_1\ne \lambda_2}} &e^{-\frac{ t(\lambda_1^2 + \lambda_2^2)}{2} } e^{-i\gamma(\lambda_1 - \lambda_2) }\frac{e^{i \lambda_1 u} - e^{i \lambda_2 u}}{i(\lambda_1 - \lambda_2)} \\
		&\times \frac{\sin{(\frac{\pi}{t} u + i\pi\lambda_1)}}{\frac{\pi}{t} u + i \pi \lambda_1} \frac{\sin{(\frac{\pi}{t} u + i\pi\lambda_2)}}{\frac{\pi}{t} u + i \pi \lambda_2} \, du + O\left(\frac{1}{|a|}\right),
	\end{aligned}
\end{equation}
whose leading term is obtained from~$I_2(a)$ in~\eqref{eq2.113} by changing~$\phi(a) \mapsto -\gamma$. Consequently,
\begin{equation}
	\label{eq:bulk_proof_eq3}
	\hat{I}_2(a) =\frac{t^2}{2\pi^2} \intl_{0}^{+\infty} \frac{\rho_{\gamma}(s)}{s}\, ds + O\left(\frac{1}{|a|}\right),
\end{equation}
as~$a \to -\infty$.

Gathering all the terms from~\eqref{eq:bulk_proof_eq1}, \eqref{eq:bulk_proof_eq2}, and~\eqref{eq:bulk_proof_eq3}, we arrive at~\eqref{eq:th1bulk_var}. As a final remark, note that the mechanism behind the variance saturation comes from the asymptotics we borrowed from the proof of Theorem~\ref{thm1}, and thus is exactly the same. The proof is concluded.

\section*{Acknowledgements}
This work was conceived and carried out during a research appointment at the Royal Institute of Technology (KTH) in Stockholm, Sweden. I am deeply grateful to KTH and, in particular, to M.~Duits for their hospitality and administrative assistance. This work received support from the European Research Council (ERC), Grant Agreement No.~101002013. I am also deeply grateful to A.~I.~Bufetov for useful discussions and to M.~Duits for pointing out~\cite{BreuerDuits}.


\end{document}